\documentclass[12pt]{amsart}

\usepackage{mathtools}
\usepackage{enumitem}
\usepackage[T1]{fontenc}
\ifdefined\XeTeXversion
  \catcode"0103=\active
  \defă{\u{a}}
\fi
\usepackage{bm}
\usepackage[
  backend=biber,
  style=ieee,
  sorting=nyt,
  maxbibnames=6, minbibnames=3,
  maxsortnames=6, minsortnames=3,
  maxcitenames=3, mincitenames=3
]{biblatex}
\def\ManuscriptTitle{Projectivity of Bridgeland Moduli Spaces on Twisted Varieties}
\usepackage[pdftitle={\ManuscriptTitle},pdfauthor={Howard Nuer, Tuomas Tajakka, Sofia Tirabassi}]{hyperref}
\usepackage{amssymb}
\usepackage{graphicx}
\usepackage{url}
\usepackage{xcolor}
\hypersetup{
  colorlinks=true,
  bookmarksdepth=2,
   citecolor=blue!40!black,
   linkcolor=blue!40!black,
   urlcolor=teal}

\usepackage{tikz}
\usepackage{tikz-cd}
\usetikzlibrary{matrix,arrows}

\usepackage[capitalise]{cleveref}
\usepackage{mathrsfs}
\usepackage[margin=1.0in]{geometry}
\theoremstyle{plain}
\newtheorem{thm}{Theorem}[section]
\newtheorem{theorem}{Theorem}

\newtheorem{prop}[thm]{Proposition}
\newtheorem{lm}[thm]{Lemma}
\newtheorem{cor}[thm]{Corollary}

\theoremstyle{definition}
\newtheorem{defn}[thm]{Definition}
\crefname{lm}{Lemma}{Lemmas}
\Crefname{lm}{Lemma}{Lemmas}
\crefname{thm}{Theorem}{Theorems}
\Crefname{thm}{Theorem}{Theorems}
\crefname{cor}{Corollary}{Corollaries}
\Crefname{cor}{Corollary}{Corollaries}
\crefname{prop}{Proposition}{Propositions}
\Crefname{prop}{Proposition}{Propositions}
\crefname{defn}{Definition}{Definitions}
\Crefname{defn}{Definition}{Definitions}

\AddToHook{env/lm/begin}{\crefalias{thm}{lm}}
\AddToHook{env/prop/begin}{\crefalias{thm}{prop}}
\AddToHook{env/cor/begin}{\crefalias{thm}{cor}}
\AddToHook{env/defn/begin}{\crefalias{thm}{defn}}

\newcommand{\bA}{\mathbf{A}}
\newcommand{\bC}{\mathbf{C}}
\newcommand{\bG}{\mathbf{G}}
\newcommand{\bH}{\mathbf{H}}
\newcommand{\bP}{\mathbf{P}}
\newcommand{\bQ}{\mathbf{Q}}
\newcommand{\bR}{\mathbf{R}}
\newcommand{\bZ}{\mathbf{Z}}

\newcommand{\bmu}{\bm{\mu}}

\newcommand{\cD}{\mathcal{D}}
\newcommand{\cE}{\mathcal{E}}
\newcommand{\cF}{\mathcal{F}}
\newcommand{\cL}{\mathcal{L}}
\newcommand{\cM}{\mathcal{M}}
\newcommand{\cO}{\mathcal{O}}
\newcommand{\cP}{\mathcal{P}}
\newcommand{\cU}{\mathcal{U}}

\newcommand{\scX}{\mathscr{X}}

\newcommand{\frA}{\mathfrak{A}}
\newcommand{\frD}{\mathfrak{D}}

\newcommand{\rmA}{\mathrm{A}}
\newcommand{\rmD}{\mathrm{D}}
\newcommand{\rmH}{\mathrm{H}}
\newcommand{\rmK}{\mathrm{K}}
\newcommand{\rmN}{\mathrm{N}}
\newcommand{\rmR}{\mathrm{R}}

\DeclareMathOperator{\Br}{\mathrm{Br}}
\DeclareMathOperator{\Coh}{\mathrm{Coh}}
\DeclareMathOperator{\Ext}{\mathrm{Ext}}
\DeclareMathOperator{\Hom}{\mathrm{Hom}}
\DeclareMathOperator{\Ker}{\mathrm{Ker}}
\DeclareMathOperator{\Pic}{\mathrm{Pic}}
\DeclareMathOperator{\Stab}{\mathrm{Stab}}
\DeclareMathOperator{\Spec}{\mathrm{Spec}}
\DeclareMathOperator{\sHom}{\mathcal{H}\hspace*{-1.5pt}\mathit{om}}
\DeclareMathOperator{\sEnd}{\mathcal{E}\hspace*{-1.5pt}\mathit{nd}}

\newcommand{\num}{\mathrm{num}}
\newcommand{\Td}{\mathrm{Td}}
\newcommand{\id}{\mathrm{id}}
\DeclareMathOperator{\ch}{\mathrm{ch}}
\newcommand{\Kn}{\rmK_\num}
\newcommand{\GL}{\mathrm{GL}}

\newcommand{\qc}{\mathrm{qc}}
\newcommand{\perf}{\mathrm{perf}}
\newcommand{\pug}{\mathrm{pug}}
\newcommand{\st}{\mathrm{st}}

\title[Projectivity of Bridgeland Moduli Spaces]{Projectivity of Bridgeland Moduli Spaces\\
    on Twisted Varieties}
\author{Howard Nuer}
\address[Howard Nuer]{Faculty of Mathematics \\
Technion, Israel Institute of Technology}
\email[Howard Nuer]{\href{mailto:hnuer@technion.ac.il}{\nolinkurl{hnuer@technion.ac.il}}}
\author{Tuomas Tajakka}
\author{Sofia Tirabassi}
\address[Tuomas Tajakka and Sofia Tirabassi]{Department of Mathematics,
Stockholm University, Albano, Stockholm, Sweden}
\email[Tuomas Tajakka]{\href{mailto:tajakka@math.su.se}{\nolinkurl{tajakka@math.su.se}}}
\email[Sofia Tirabassi]{\href{mailto:tirabassi@math.su.se}{\nolinkurl{tirabassi@math.su.se}}}
\DeclareMathOperator{\rk}{\mathrm{rk}}
\numberwithin{equation}{section}
\begin{document}
\begin{abstract}
Let $X$ be a smooth projective complex variety, $\alpha$ a Brauer
class on $X$ and $\sigma$ a Bridgeland stability condition on the
bounded derived category of $\alpha$-twisted coherent sheaves.
We give a criterion for the projectivity of the good moduli spaces
of $\sigma$-semistable objects of fixed numerical class and phase.
More precisely, assume that $\sigma$ satisfies the support property
with respect to the full numerical Grothendieck group and that,
for some classical generator $G$, the dimension of $\Hom(G,E)$
is bounded by a constant multiple of the mass of $E$ for all $E$.
We prove that the Bayer--Macr\`i class on each nonempty such
moduli space of nonzero class is ample. As a consequence we obtain
projectivity throughout every connected component containing a
stability condition constructed by Z.~Li. We make no primitivity
or genericity assumption. In particular, our result applies at
intersections of walls.
\end{abstract}
\maketitle

\begingroup
\small
\setlength{\parskip}{0pt}
\tableofcontents
\endgroup

\section*{Introduction}

Given a smooth projective variety $X$ over $\bC$, one would like to
know when the moduli spaces of Bridgeland semistable objects on $X$
are projective. In the case of Gieseker-semistable sheaves the construction of the moduli space by geometric invariant theory
furnishes us with an ample line bundle. For Bridgeland stability
one has a natural numerical divisor class, due to Bayer and
Macr\`i. Their Positivity Lemma describes precisely the curves on
which this class has degree zero. Even when the resulting class on
the moduli space has positive degree on every curve, it remains to
prove that it is ample.

This question was raised in arbitrary dimension by C.~Li, Zhiyu
Liu, Ziqi Liu, Macr\`i, Perry, Stellari and Zhao
\cite[\S1.7]{LLLMPStZ26}. In this paper we answer it for their
stability conditions on a smooth projective variety over $\bC$,
fixing the numerical class and the phase. We prove a more general
result which applies also to twisted sheaves.

\subsection*{Statement of the results}
Let $\alpha$ be an element of the Brauer group
$\Br(X)=\rmH^2_{\text{\'et}}(X,\bG_m)_{\mathrm{tors}}$, where
$\bG_m$ denotes the multiplicative group. We write
$\cD=\rmD^b(X,\alpha)$ for the bounded derived category of
$\alpha$-twisted coherent sheaves. The gluing maps of such a sheaf
satisfy the cocycle condition up to a scalar cocycle representing
$\alpha$ (\cref{sub:preBr}). We omit $\alpha$ when it is zero.

Write $[E]$ for the class of $E$ in the numerical Grothendieck group
$\Kn(X,\alpha)$, the quotient of the Grothendieck group of $\cD$ by
the radical of the Euler pairing
\[
  \chi(E,F)=\sum_i(-1)^i\dim_\bC\Hom(E,F[i]).
\]
Here $[i]$ denotes the shift by $i$. A class is \emph{primitive}
if it is nonzero and indivisible.

Let $\sigma$ be a stability condition on $\cD$ in the sense of
\cite[Definition~1.1]{bridgeland2007stability} with central charge
$Z=Z_\sigma\colon\Kn(X,\alpha)\to\bC$. We assume the \emph{full
numerical support property}, i.e., for some norm on
$\Kn(X,\alpha)\otimes\bR$ and some $C>0$ we have
$\|[E]\|\le C|Z(E)|$ for every $\sigma$-semistable object $E$,
where $Z(E)=Z([E])$. For each $\phi\in\bR$, the semistable objects
of phase $\phi$ together with zero form an abelian category
$\cP_\sigma(\phi)$, and $Z(E)\in\bR_{>0}e^{i\pi\phi}$ for each
nonzero object in it. Its simple objects are called stable.
Each object has a finite filtration with stable quotients, called
a Jordan--H\"older filtration. Two objects are \emph{$S$-equivalent}
if they have the same stable factors, counted with multiplicities
(\cref{sub:vw}).

For $0\ne v\in\Kn(X,\alpha)$ write $\cM_\sigma(v,\phi)$ for the
stack of semistable objects of class $v$ and phase $\phi$, and
$M_\sigma(v,\phi)$ for its good moduli space when it exists.
Recall that a quasi-compact morphism
$\pi\colon\cM\to M$ to an algebraic space is a \emph{good moduli
space} if $\pi_*$ is exact on quasi-coherent sheaves and
$\cO_M\to\pi_*\cO_\cM$ is an isomorphism
\cite[Definition~4.1]{Alper2013Good}. In our case its closed points
parametrize $S$-equivalence classes (\cref{lm:closed-and-lifts}).

To a family of such objects Bayer and Macr\`i associate a nef divisor
class, i.e., one of nonnegative degree on every projective integral
curve. By their Positivity Lemma
\cite[Theorem~1.1 and Lemma~3.3]{BMprojectivity}, the degree vanishes
precisely when the objects parametrized by two general points of the
curve are $S$-equivalent. Under the hypotheses of
\cite[Theorem~21.25]{BLMNPS2021}, the class thus descends to a
strictly nef class $\ell_\sigma(v)$ on the good moduli space, having
positive degree on every such curve.

Recall that $G$ is a \emph{classical generator} of $\cD$ if every
object of $\cD$ can be obtained from $G$ in finitely many steps by
taking shifts, finite direct sums, cones and direct summands
\cite[Tags~0ATG and~09SJ(1)]{stacks-project}. Every nonzero object
$E$ has a Harder--Narasimhan filtration with semistable factors
$A_i$ of strictly decreasing phases. Its \emph{mass} is
$m_\sigma(E)=\sum_i|Z(A_i)|$, and $m_\sigma(0)=0$
\cite[p.~332]{bridgeland2007stability}.
Our main result, \cref{thm:mass-ampleness}, asserts that all the
above moduli spaces exist and are projective, with ample
Bayer--Macr\`i class whenever nonempty, provided that there exist
a classical generator $G$ and a constant $C_G>0$ such that
\[
    \dim_\bC\Hom(G,E)\le C_G m_\sigma(E)
    \qquad\text{for all } E\in\cD.
\]

By a theorem of Halpern-Leistner and Robotis
\cite[Theorem~2.35 and Proposition~2.41(1),(3)]{HLR25}, a bound
by some function of the mass already suffices to show that the
stacks of semistable objects of fixed nonzero class and phase are
open and of finite type, and they admit proper good moduli spaces
(\cref{prop:fixed-phase}). We use linearity to prove ampleness.

Let $\tau$ be one of the full numerical stability conditions on
$\cD$ constructed by Z.~Li \cite[Theorem~1.1]{Li2026twisted}, and
let $\Sigma_\tau$ be its connected component in the space of full
numerical stability conditions (\cref{sub:deformations}). Li's estimates
\cite[Proposition~5.5 and Corollary~5.6]{Li2026twisted} give the
linear bound for every $\sigma\in\Sigma_\tau$. We deduce the following.

\begin{theorem}\label{intro:ample}\label{cor:li-chambers}
For every $\sigma\in\Sigma_\tau$, every nonzero class
$v\in\Kn(X,\alpha)$ and every phase $\phi\in\bR$, the stack of
$\sigma$-semistable objects of class $v$ and phase $\phi$ is open
and of finite type. Its good moduli space is a projective scheme.
If the stack is nonempty, the Bayer--Macr\`i class $\ell_\sigma(v)$
is ample.
\end{theorem}

For $w\in\Kn(X,\alpha)\setminus\bQ v$, the wall corresponding to
the decomposition $v=w+(v-w)$ consists of the stability conditions
for which there exist semistable objects of classes $w$ and $v-w$
of the same phase. A stability condition off all these walls is
called $v$-generic. In \cref{intro:ample} the class $v$ need not be
primitive and $\sigma$ may lie at the intersection of several walls.

\subsection*{Idea of the proof}
Let us explain how the linear bound enters the proof. We may assume
that the good moduli space $M=M_\sigma(v,\phi)$ is nonempty.
A priori, we know only that $M$ is a proper algebraic space.
By \cref{prop:general-bm}, the class $\ell=\ell_\sigma(v)$ is
represented by a real linear combination of determinant line bundles
on $M$. The Nakai--Moishezon criterion of Fujino and Miyamoto
\cite[Theorem~1.6 and its proof]{FujinoMiyamoto2023} applies to
real line bundles on proper algebraic spaces. Thus to prove that
$M$ is a projective scheme and $\ell$ is ample, it suffices to show
that $\ell^{\dim Y}\cdot Y>0$ for every positive-dimensional integral
closed subspace $Y\subseteq M$.

If $Y$ lies in the strictly semistable locus, i.e., no point of $Y$
is represented by a stable object, we argue by induction on the mass
using the finiteness of the direct sum morphisms (\cref{lm:finite-sums}).

Suppose that $Y$ meets the stable locus. By
\cite[Theorem~1.1 and Remark~1.2(ii)]{BejleriElmantoSatriano2025}
and resolution of singularities, we can find an alteration
$f\colon T\to Y$, i.e., a proper, surjective, generically finite
morphism, with $T$ smooth projective and $f$ induced by a family
of semistable objects.
Choose $x\in T$ with stable fibre $S$ such that $f^{-1}(f(x))$ is
finite. Since $G$ classically generates $\cD$, the linear bound holds
with $S$ in place of $G$ and a constant $C_S$ depending on $S$.

Let $C\subset T$ be an integral curve through $x$ and let $\cE$
be the pullback of the family to the normalization $\widetilde C$.
Write $p$ and $q$ for the projections of $X\times\widetilde C$
to $X$ and $\widetilde C$, respectively. For a line bundle $N$
on $\widetilde C$ consider the integral transform
$\Phi(N)=\rmR p_*(\cE\otimes q^*N)$, where $\rmR p_*$ denotes
derived pushforward.
The inverse image of $x$ on the normalization has length
$\operatorname{mult}_x C$, and the family restricts to the constant
family with fibre $S$ on this subscheme. For suitable $N$ we deduce that
\[
  \operatorname{mult}_x C
  \le \dim_\bC\Hom(S,\Phi(N)[1])
  \le C_S m_\sigma(\Phi(N)).
\]
For a very general line bundle $N$ of a suitable degree, i.e.,
outside a countable union of proper closed subsets of the
corresponding Picard variety, we show that
$m_\sigma(\Phi(N))\le A(f^*\ell\cdot C)+B$, with $A$ and $B$
independent of $C$ (\cref{lm:mass-transform}).
On a cover of degree $k$ both the
length and the degree are multiplied by $k$, while $B$ stays fixed.
Dividing by $k$ and letting $k$ tend to infinity gives
$f^*\ell\cdot C\ge\delta_x\operatorname{mult}_x C$ for some
$\delta_x>0$ independent of $C$. This implies the required positivity
of the top self-intersection.

\subsection*{Relation to earlier work}
Projectivity for $v$-generic stability conditions in the distinguished
component was known on K3 surfaces
\cite[Theorem~1.3(a)--(b)]{BMprojectivity}, abelian surfaces
\cite[Theorem~1.4]{MYYSomeModuli} and Enriques surfaces
\cite[Theorems~1.1 and~1.2(a)]{Nuer2014Enriques}.
For $v^2=-\chi(v,v)\ge0$, see also \cite[Theorem~3.13]{Yoshioka2016Remarks}
for classical Enriques surfaces and
\cite[Theorems~8.6 and~11.2]{Nuer2021bielliptic} for bielliptic surfaces.
The comparison with Gieseker moduli spaces used for abelian
surfaces also applies to K3 surfaces of Picard number one.
For the large volume limit see
\cite[Propositions~3.2.1 and~3.2.7]{MYY2018}.

These results also give ampleness of $\ell_\sigma(v)$ on K3 and
Enriques surfaces and, for fixed determinant, on bielliptic surfaces.
On twisted K3 and abelian surfaces, Debarre and Macr\`i used an
argument of Sacc\`a to prove ampleness in the distinguished component
when every semistable object of class $v$ is stable
\cite[Theorem~4.8 and Proposition~4.9]{DebarreMacriCompleteCurves}.

On a K3 surface, let $M$ be the moduli space of Gieseker-stable
sheaves of primitive Mukai vector $v$ with $v^2>0$ for a generic
polarization. Bayer and Macr\`i showed that varying $\sigma$ gives
every smooth birational model of $M$ with trivial canonical bundle
\cite[Theorem~1.2(c)]{BMmmp}.

In arbitrary dimension, C.~Li constructed stability conditions on
smooth projective complex varieties \cite[Theorem~1.1]{Li2026Remark}.
For the extension to projective families
\cite[Theorem~1.1]{LLLMPStZ26}, the relative good moduli spaces
in characteristic zero are proper and the Bayer--Macr\`i class
is relatively strictly nef \cite[Theorems~21.24 and~21.25]{BLMNPS2021}
(see \cite[Remarks~8.18(2) and~10.4]{LLLMPStZ26}).
On a smooth projective variety over $\bC$, Cheng
\cite[Theorem~2.1 and Corollary~2.3]{ChengFullSupport2026} deduces
the full numerical support property from the linear bound of
\cite[Theorem~1.3]{LLLMPStZ26}.
Thus \cref{thm:mass-ampleness} answers the projectivity question
of \cite[\S1.7]{LLLMPStZ26} for fixed numerical class and phase.
Z.~Li establishes the linear bound and full numerical support in
the twisted case of \cref{intro:ample}.

On untwisted surfaces the second author proved ampleness on the
vertical wall, where the charges of a class of positive rank and
a skyscraper sheaf are collinear \cite[Theorem~6.9]{taj}.
Cheng and Feyzbakhsh identified the heart of C.~Li's stability
conditions on surfaces as a tilt with respect to slope stability
and computed the central charge
\cite[Lemma~3.2 and the preceding display]{ChengFeyzbakhsh2026}.
In \cite{NTTWalls} we extend this comparison to twisted surfaces
and apply \cref{intro:ample} to moduli spaces on walls.

\subsection*{Organization of the paper}
In \cref{sec:preliminaries} we fix our conventions for twisted
sheaves and their numerical invariants. We also prove the estimate
on phases needed in \cref{sub:mass-picard}. In
\cref{sec:determinantal} we construct the Bayer--Macr\`i class on
the good moduli space by descent of determinant line bundles.
Finally, in \cref{sec:mass-ampleness} we prove the ampleness
criterion and deduce \cref{intro:ample}.

\subsection*{Notation}
We work over $\bC$.
We write $\cO_X$ for the structure sheaf, $\omega_X$ for the
canonical bundle and $K_X$ for its class, in additive or
multiplicative notation as appropriate. We write $\Pic(X)$ for the
group of line bundles up to isomorphism and $A[n]$ for the subgroup
of an abelian group $A$ killed by $n$. We denote sheaf
Hom and End by $\sHom$ and $\sEnd$, and write $\Ext^i(E,F)$ for
$\Hom(E,F[i])$. In derived categories, pullbacks, pushforwards
and tensor products are derived unless otherwise indicated.
We write $\bH^i$ for the cohomology sheaves and $\rmH^i$ for
sheaf cohomology. We use $(-)^\vee$ for the dual of a sheaf and
for the derived dual of a complex. The exterior product
$E\boxtimes F$ is the tensor product of the pullbacks to the product
by the two projections.
\subsection*{Acknowledgments}
Sofia Tirabassi would like to thank J.~Alper and D.~Rydh for interesting
mathematical discussions about moduli stacks and good moduli spaces.
Howard Nuer was partially supported by grant~3175/25 from the
Israel Science Foundation. Sofia Tirabassi was partially supported
by grant~\mbox{VR2023-03837} from the Swedish Research Council and
by grant~2023.0395 from the Knut and Alice Wallenberg Foundation.\par

\subsection*{AI Disclosure}
Howard Nuer used OpenAI's Codex with \mbox{GPT-6 Astra},
\mbox{GPT-6.2 Astra} and \mbox{GPT-6.3 Astra} to help develop and
check proofs and verify references.
He also used these models to draft and edit the text.
Sofia Tirabassi used Anthropic's Claude Opus~5.5 and Fable~5.2 to
check and improve existing arguments and proofs. She also used them
to improve the exposition and edit the text.
We take full responsibility for the proofs, references and conclusions.

\section{Numerical and categorical preliminaries}\label{sec:preliminaries}

We recall the two descriptions of twisted
sheaves we will use and fix our conventions for the Chern character
and the Euler pairing. In \cref{sub:deformations} we show how to
control the stable factors of objects of bounded mass under a
deformation. We conclude by describing families of twisted complexes
in terms of a Brauer--Severi variety, a fibration which is \'etale
locally a projective space over the base.

Let $\bmu_n$ denote the group of $n$-th roots of unity. For
$H=\bG_m$ or $\bmu_n$, a gerbe banded by $H$ is \'etale locally the
classifying stack $\mathrm B H$ of $H$-torsors, with the
automorphism groups of its objects identified compatibly with $H$.
A sheaf has weight $j$ if each stabilizer element $\zeta$ acts by
$\zeta^j$. Weights add under tensor product and change sign under
duality. Sheaves of weight zero descend to the base.

\subsection{Twisted sheaves and Morita equivalence}\label{sub:preBr}
Let $X$ be a smooth projective variety of dimension $d$ and
$\alpha\in\Br(X)$. We follow \cite[\S2.1, pp.~67--68]{HLT} and
work with a gerbe representing $\alpha$. Fix $n>0$ such that
$n\alpha=0$. By the Kummer sequence \cite[Tag~03PL]{stacks-project},
$\alpha$ lifts to a class $\alpha'\in\rmH^2_{\text{\'et}}(X,\bmu_n)$.
Choose a $\bmu_n$-gerbe $\pi\colon\scX\to X$ of class $\alpha'$
\cite[Theorem~3.11]{BerghSchnurer2021}.

For $j\in\bZ/n\bZ$ we denote the category of coherent sheaves of
weight $j$ on $\scX$ by $\Coh(\scX,j)$ and its bounded derived
category by $\rmD^b(\scX,j)$.
The character $\zeta\mapsto\zeta^j$ sends $\alpha'$ to $j\alpha$.
Thus \cite[Corollaries~4.11 and~5.8]{BerghSchnurer2021} give an equivalence
\[
  \rmD^b(\scX,j)\simeq\rmD^b(X,j\alpha).
\]
In particular, up to equivalence this category depends only on $j\alpha$.

For a closed point $x\in X$, let $i_x\colon\scX_x\hookrightarrow\scX$
be the inclusion of the fibre. Since $\scX_x\simeq\mathrm B\bmu_n$,
there is a unique line bundle $\mathcal L_x$ of weight one on
$\scX_x$ up to isomorphism \cite[Tags~06QG and~06WT]{stacks-project}.
We call $\cO_x\coloneqq i_{x*}\mathcal L_x$ the \emph{twisted
skyscraper sheaf} at $x$.

We will also use the description of twisted sheaves as modules over
an Azumaya algebra, i.e., an algebra which is \'etale locally a
matrix algebra. By Gabber's theorem \cite[Theorem~1.1]{deJong-Gabber}
and \cite[Corollary~2.2.2.2]{Lie2007}, there is a locally free
sheaf $\cU$ of weight one and positive rank on $\scX$. Set
\[
  \mathscr A=\pi_*\sEnd(\cU),\qquad
  \mathcal A_\cU=\mathscr A^{\mathrm{op}}.
\]
Our convention for the transition maps of $\cU$ is
$g_{ij}g_{jk}=\alpha_{ijk}g_{ik}$, where $(\alpha_{ijk})$ represents
$\alpha$. The transition maps of $\mathscr A$ are then
$\operatorname{Ad}_{g_{ij}}$ (conjugation by $g_{ij}$), so $[\mathscr A]=\alpha$ and
$[\mathcal A_\cU]=-\alpha$ \cite[\S2.13]{deJong-Gabber}. By
precomposition, $\pi_*\sHom(\cU,\cE)$ is a right $\mathscr A$-module.
The functor $\cE\mapsto\pi_*\sHom(\cU,\cE)$ gives the Morita
equivalences \cite[Proposition~2.2.2.3]{Lie2007}
\[
  \Coh(\scX,1)\simeq\Coh_{\mathrm{right}}(X,\mathscr A)
  \simeq\Coh_{\mathrm{left}}(X,\mathcal A_\cU).
\]
These equivalences commute with base change, as one sees \'etale
locally for matrix algebras.

\label{sub:pb}%
Since $\bmu_n$ acts on $\cU$ by scalars, the bundle of
lines in $\cU$ descends to a Brauer--Severi variety $P\to X$ of class
$\alpha$ in the convention of \cite[(6.1) and Remark~6.1]{BerghSchnurer2021}.

\subsection{The normalized Chern character}\label{sub:normalized-ch}

We write $\rmA^p(X)$ for the Chow group of codimension-$p$ cycles
modulo rational equivalence and $\rmN^p(X)$ for its quotient by
numerical equivalence. We write $\rmA^*(X)$ and $\rmN^*(X)$ for
the corresponding graded rings. Subscripts $\bQ$ and $\bR$ denote
extension of scalars. For $c=\sum_p c_p$ with $c_p$ of codimension
$p$ we put $c^\vee=\sum_p(-1)^p c_p$ and $\int_X c=\deg c_d$.
We use the same grading on $\scX$.

We write $\ch_X\colon\rmK^0(X)\to\rmA^*(X)_\bQ$ for the ordinary
Chern character on $X$ and use the same symbol for the induced map
$\Kn(X)\to\rmN^*(X)_\bQ$. For an object $E$ on the gerbe,
$\ch_\scX(E)$ is its Chern character in $\rmA^*(\scX)_\bQ$ and
$\ch(E)$ its normalized Chern character in $\rmA^*(X)_\bQ$.
We denote the respective components of codimension $i$ by
$\ch_{X,i}$, $\ch_{\scX,i}$ and $\ch_i$.

On coherent sheaves, $\pi_*$ takes the summand of weight zero and
descends it to $X$. In particular, it is exact
\cite[Theorem~4.7 and Proposition~4.10]{BerghSchnurer2021}.
On rational Chow groups, $\pi_*$ is an isomorphism and
$\pi_*1=1/n$ by \cite[Propositions~6.1(i) and~1.17]{Vistoli1989}.
The projection formula gives $\pi_*\pi^*c=c/n$. Thus $\pi^*$ is
a ring isomorphism with inverse $n\pi_*$.

The stack $\scX$ is smooth and has the resolution property, i.e.,
every coherent sheaf is a quotient of a vector bundle
\cite[Corollary~2.2.7.21]{Lie2007}. Thus every coherent
sheaf on $\scX$ admits a finite locally free resolution, and we can
use the Chern character of \cite[\S2.2.7]{Lie2007}.
\begin{defn}\label{def:normalized-ch}
  For $\cE\in\rmD^b(\scX,j)$ we define the \emph{normalized Chern character} by
  \[
    \ch(\cE)\coloneqq(\pi^*)^{-1}\ch_\scX(\cE)
       =n\,\pi_*\ch_\scX(\cE)\in\rmA^*(X)_\bQ.
  \]
  We use the same notation for its image in $\rmN^*(X)_\bQ$. For
  $B\in\rmN^1(X)_\bR$ we set
  $\ch^B(\cE)\coloneqq e^{-B}\ch(\cE)\in\rmN^*(X)_\bR$
  as in \cite[Definition~10.2]{HP24}.
\end{defn}

We write $\ch_p^B$ for the codimension-$p$ component of $\ch^B$.
We have $\ch_0=\rk$ and $\ch_1=c_1$.
For the fixed gerbe $\scX$, this normalization gives
$\ch(\pi^*G)=\ch_X(G)$ for $G\in\rmD^b(X)$. It is additive in exact
triangles and multiplicative under tensor products, even when the
weights differ. Write $k(x)$ for the residue field of $x$, also
viewed as a skyscraper sheaf, and $[x]$ for the class of the point.
Then $\ch(\cO_x)=[x]$. Indeed, if $\rk\cU=r$, then
$\cU^\vee\otimes\cO_x\simeq\pi^*k(x)^{\oplus r}$.
Thus $\ch(\cU^\vee)\ch(\cO_x)=r[x]$, and $\ch(\cU^\vee)$ is a unit
with constant term $r$.

In integrals involving real numerical classes, we take all factors,
including $\Td_X$, modulo numerical equivalence.

\subsection{Euler pairing and the numerical Grothendieck group}\label{sub:Knum}
\begin{defn}
  Following \cite[Definition~2.2.7.6]{Lie2007}, we define the
  \emph{geometric Euler characteristic} of a coherent sheaf $F$ on $\scX$ by
  \[
    \chi^g(\scX,F)\coloneqq n\int_\scX\ch_\scX(F)\Td_\scX
    =\int_X\ch(F)\Td_X.
  \]
\end{defn}
Here $\Td_\scX=\pi^*\Td_X$. The usual Euler characteristic
\[
  \chi(\scX,F)=\sum_i(-1)^i\dim\rmH^i(\scX,F)
\]
vanishes if $F$ has nonzero weight modulo $n$, since $\pi_*F=0$.
In weight zero the two Euler characteristics agree.
\begin{lm}[{\cite[Remark~2.2.7.7]{Lie2007}}]\label{lemma:euler-geometric}
  If $F$ is a coherent sheaf on $X$, then
  \[ \chi^g(\scX, \pi^* F) = \chi(\scX, \pi^* F) = \chi(X, F). \]
\end{lm}

\begin{lm}\label{lemma:euler-pairing}
  If $\cE,\cF\in\rmD^b(\scX,j)$ have the same weight, then
  \[
    \chi(\cE,\cF)\coloneqq\sum_i(-1)^i\dim\Ext^i(\cE,\cF)=\int_X\ch(\cE)^\vee\ch(\cF)\Td_X.
  \]
\end{lm}
\begin{proof}
  Write $\cE^\vee\otimes^{\mathbf L}\cF=\pi^*G$, which is possible
  since the two weights agree. By \cref{lemma:euler-geometric}
  and additivity, $\chi(\cE,\cF)=\chi(X,G)$. Now apply Riemann--Roch
  on $X$ and use $\ch_X(G)=\ch(\cE)^\vee\ch(\cF)$.
\end{proof}

We write $\rmK_0$, or simply $\rmK$, for the Grothendieck group
generated by classes of objects with the relations $[B]=[A]+[C]$
for exact triangles $A\to B\to C\to A[1]$ (short exact sequences
in an abelian category). By Serre duality the left and right
radicals of $\chi$ coincide
\cite[Remark~2.11(1) and Example~4.23]{HP24}. As in
\cite[Definition~2.10]{HP24}, we define the \emph{numerical
Grothendieck group} by
\[
  \Kn(\scX,1)\coloneqq
  \rmK_0(\rmD^b(\scX,1))/\operatorname{rad}\chi.
\]
Via the equivalence of \cref{sub:preBr} we identify this group
with $\Kn(X,\alpha)$ and use $[E]$ also for the numerical class of $E$.

\begin{prop}\label{prop:Knum}
  The normalized Chern character induces an injection
  \[
    \ch\colon\Kn(\scX,1)\hookrightarrow\rmN^*(X)_\bQ
  \]
  with torsion cokernel. In particular, it induces an isomorphism
  $\Kn(\scX,1)\otimes\bQ\simeq\rmN^*(X)_\bQ$. The group
  $\Kn(\scX,1)$ is free of finite rank $\dim_\bQ\rmN^*(X)_\bQ$.
\end{prop}
\begin{proof}
  Under the Morita equivalence of \cref{sub:preBr}, forgetting
  the module structure amounts to applying the functor
  $E\mapsto\pi_*(\cU^\vee\otimes E)$. By
  \cite[Proposition~4.3 and its proof]{Li2026twisted}, applied on
  each connected component of $X$, this induces an injection
  $u\colon\Kn(\scX,1)\hookrightarrow\Kn(X)$ of free abelian groups
  of finite rank which becomes an isomorphism over $\bQ$.
  Since $\cU^\vee\otimes E$ has weight zero, we have
  \[
    \ch(E)=\ch(\cU^\vee)^{-1}\ch_X(u(E))
    \quad\text{in }\rmN^*(X)_\bQ.
  \]
  Thus $\ch$ descends to numerical classes. The result follows
  since $\ch(\cU^\vee)$ is a unit and Riemann--Roch identifies
  $\Kn(X)\otimes\bQ$ with $\rmN^*(X)_\bQ$ via $\ch_X$
  \cite[proof of Lemma~10.1]{HP24}.
\end{proof}

\subsection{Numerical stability conditions}\label{sub:vw}
Let $\frD$ be a triangulated category and fix a homomorphism
$v\colon\rmK(\frD)\to\Lambda$ to a free abelian group of finite
rank. We write $v(E)=v([E])$ and $Z(E)=Z(v(E))$ for
$Z\in\Hom(\Lambda,\bC)$. We also use $v$ for a fixed class in
$\Lambda$ when there is no risk of confusion.

Recall that a bounded heart $\frA\subset\frD$ is the heart of a
bounded $t$-structure. Thus $\Hom(\frA,\frA[i])=0$ for $i<0$ and
every nonzero object has a finite filtration by triangles with
factors in $\frA[k]$ for strictly decreasing $k$. Short exact
sequences in $\frA$ correspond to exact triangles with terms in
$\frA$.

We call $Z\circ v$ a \emph{stability function} on $\frA$ if
$Z(E)\in\mathbb H=\{z\in\bC\mid\Im z>0\}\cup\bR_{<0}$ for
$0\ne E\in\frA$. Its \emph{phase} $\phi(E)\in(0,1]$ is determined
by $Z(E)=|Z(E)|e^{i\pi\phi(E)}$. We call $E$ \emph{semistable}
if $\phi(F)\le\phi(E)$ for each nonzero proper subobject $F\subset E$,
and \emph{stable} if the inequalities are strict. The
\emph{Harder--Narasimhan property} requires every nonzero object of
$\frA$ to admit a finite filtration with semistable quotients of
strictly decreasing phases.

\begin{defn}\label{def:support}
A \emph{stability condition} on $\frD$ with respect to $v$ is a pair
$\sigma=(\frA,Z)$ consisting of the heart $\frA$ of a bounded
$t$-structure and a central charge $Z\colon\Lambda\to\bC$ satisfying
the following conditions.
\begin{enumerate}
  \item The composite $Z\circ v$ is a stability function on $\frA$
  with the Harder--Narasimhan property
  \cite[Definitions~2.1--2.3 and Proposition~5.3]{bridgeland2007stability}.
  \item The pair satisfies the \emph{support property}
  \cite[Definition~11.3]{BMS2016}. There is a quadratic form $\Delta$
  on $\Lambda_\bR$ that is negative definite on $\Ker Z$ and satisfies
  $\Delta(v(E))\ge0$ for every $Z$-semistable object $E\in\frA$.
  Here and throughout, $Z$ also denotes the real-linear extension
  of the central charge to $\Lambda_\bR$.
\end{enumerate}
\end{defn}
In $\frA$ we also call $Z$-semistable objects $\sigma$-semistable,
and similarly for stable objects.
We call a quadratic form as in \cref{def:support} a \emph{support
form}.

\subsubsection{Slicings and the action of $\widetilde{\GL}^+(2,\bR)$}\label{sub:slicings}
Equivalently we write $\sigma=(Z,\cP)=(Z_\sigma,\cP_\sigma)$,
where $\cP$ is the associated \emph{slicing}
\cite[Definitions~3.3, 5.1 and Proposition~5.3]{bridgeland2007stability}.
For $0<\phi\le1$, the slice $\cP(\phi)$ consists of zero and the
semistable objects of $\frA$ of phase $\phi$. We extend the slicing
to all real phases by $\cP(\phi+1)=\cP(\phi)[1]$. For an interval
$I\subset\bR$, let $\cP(I)$ be the extension closure of the slices
of phases in $I$, i.e., the subcategory of their finite iterated
extensions. In particular, $\frA=\cP(0,1]$. Each slice is
abelian, and its simple objects are the stable objects of that phase
\cite[Lemma~5.2 and the preceding paragraph]{bridgeland2007stability}.

We have $\Hom(\cP(\phi),\cP(\psi))=0$ for $\phi>\psi$. Every
$0\ne E\in\frD$ admits a Harder--Narasimhan (HN) filtration
$0=E_0\to E_1\to\cdots\to E_m=E$ with cones
$0\ne A_i\in\cP(\phi_i)$ of strictly decreasing phases
$\phi_1>\cdots>\phi_m$. We write
\[
  \phi^+_\sigma(E)=\phi_1,\qquad \phi^-_\sigma(E)=\phi_m,\qquad
  m_\sigma(E)=\sum_{i=1}^m|Z(A_i)|
\]
for the extreme phases and the \emph{mass} of $E$
\cite[p.~332]{bridgeland2007stability}. We set $m_\sigma(0)=0$.
The triangle inequality gives $m_\sigma(E)\ge|Z(E)|$, with equality
when $E$ is semistable.

We use Bridgeland's generalized metric
\cite[Proposition~8.1]{bridgeland2007stability}
\[
 d(\sigma,\tau)=\sup_{E\ne0}\max\left\{
   \max_{\pm}|\phi^\pm_\sigma(E)-\phi^\pm_\tau(E)|,\,
   \left|\log\frac{m_\sigma(E)}{m_\tau(E)}\right|\right\}.
\]
In particular, $d(\sigma,\tau)\le r$ implies
$e^{-r}m_\tau(E)\le m_\sigma(E)\le e^r m_\tau(E)$ for all $E$.

Let $\widetilde{\GL}^+(2,\bR)$ denote the universal cover of the
group of real $2\times2$ matrices of positive determinant.
By \cite[Lemma~8.2]{bridgeland2007stability}, its right action on
stability conditions is given by
\[
  (Z,\cP)\cdot(M,f)=(M^{-1}\circ Z,\cP\circ f).
\]
Here $f$ is an increasing lift of the action of $M\in\GL^+(2,\bR)$
on rays, with $M(e^{i\pi\phi})\in\bR_{>0}e^{i\pi f(\phi)}$ and
$f(\phi+1)=f(\phi)+1$. The semistable objects are unchanged.
An object of phase $\phi$ now has phase $f^{-1}(\phi)$, and the new
heart is $\cP(f(0),f(0)+1]$. In particular,
$\sigma\cdot((-1)^n\mathrm{I}_2,\phi\mapsto\phi+n)=\sigma[n]$
has heart $\frA[n]$.

\subsubsection{Deformations and uniform control of factors}\label{sub:deformations}
Assume that $\rk\Lambda>0$ and that the image of $v$ spans
$\Lambda_\bR$. We may replace $\Lambda$ by $\operatorname{im}v$
without changing the central charges or the support property.
Write $\Stab_\Lambda(\frD)$ for the space of stability conditions
of \cref{def:support} with the generalized metric $d$. For a quotient
$\Kn(\scX,1)\twoheadrightarrow\Lambda$ we write
$\Stab_\Lambda(\scX,1)=\Stab_\Lambda(\rmD^b(\scX,1))$, omitting
the subscript when $\Lambda=\Kn(\scX,1)$. In particular
$\Stab(X,\alpha)=\Stab(\scX,1)$.

\begin{figure}[htbp]
\centering
\definecolor{sector}{HTML}{26496C}
\definecolor{charge}{HTML}{006D68}
\definecolor{bound}{HTML}{98470D}
\begin{tikzpicture}[>=stealth,font=\small,line cap=round,
    axis/.style={->,black!60,thin},edge/.style={->,charge,line width=1.1pt},
    guide/.style={densely dashed,thin,black!55}]
  \coordinate (O) at (0,0);
  \coordinate (U) at (50:1.72);
  \coordinate (L) at (-50:1.72);
  \coordinate (A) at (-21:3.35);
  \begin{scope}
    \clip (-.1,-1.95) rectangle (4.12,1.95);
    \fill[sector!7] (U) -- (50:7) -- (-50:7) -- (L) arc (-50:50:1.72);
    \draw[sector,semithick] (50:3) -- (O) -- (-50:3);
  \end{scope}
  \draw[axis] (-.25,0) -- (4.45,0) node[right] {$\Re$};
  \draw[bound,densely dashed] (U) -- (L);
  \draw[bound,thick] (U) arc (50:-50:1.72);
  \fill[bound] (U) circle (1.55pt) (L) circle (1.55pt);
  \draw[sector] (.48,0) arc (0:50:.48);
  \node[sector] at (25:.76) {$\alpha$};
  \node[sector,above left,inner sep=1pt] at (50:1.13) {$R$};
  \draw[guide] (A) -- (A|-O);
  \draw[edge] (O) -- (A) node[right] {$z(A)$};
  \fill (O) circle (1.25pt) node[left=5pt] {$0$};
  \fill[bound] (U|-O) circle (1.45pt) node[above right,inner sep=2pt] {$h$};
  \fill[charge] (A|-O) circle (1.4pt) node[above] {$\Re z(A)$};

  \begin{scope}[shift={(6.75,-.73)}]
    \coordinate (P0) at (0,0);
    \coordinate (P1) at (1.60,1.53);
    \coordinate (P2) at (3.59,1.81);
    \coordinate (P3) at (5.36,.58);
    \draw[axis] (-.22,0) -- (5.94,0) node[right] {$\Re$};
    \foreach \j in {0,1,2,3}
      \draw[guide] (P\j) -- (P\j|-P0) -- ++(0,-.60);
    \foreach \i/\j in {0/1,1/2,2/3}{
      \draw[edge] (P\i) -- (P\j)
        node[midway,above,sloped] {$z(A_{\j})$};
      \draw[bound,<->,semithick] ([yshift=-.43cm]P\i|-P0) --
        ([yshift=-.43cm]P\j|-P0) node[midway,below] {$\ge h$};
    }
    \fill (P0) circle (1.25pt) node[left=5pt] {$0$};
    \fill[charge] (P3) circle (1.4pt) node[right] {$z(E)$};
  \end{scope}
\end{tikzpicture}
\caption{Write $z=e^{-i\pi t}Z_\sigma$, $\alpha=\pi|I|/2$ and
$R=C^{-1}\min_{0\ne u\in\Lambda}\|u\|$. Each HN factor $A$ of
$E\in\cP_\sigma(I)$ has $v(A)\ne0$ since $z(A)\ne0$. Hence
$|z(A)|\ge C^{-1}\|v(A)\|\ge R$. The angle with the real axis is
at most $\alpha$, so each edge of the rotated HN polygon has
horizontal length at least $h=R\cos\alpha$.}
\label{fig:hn-projection}
\end{figure}
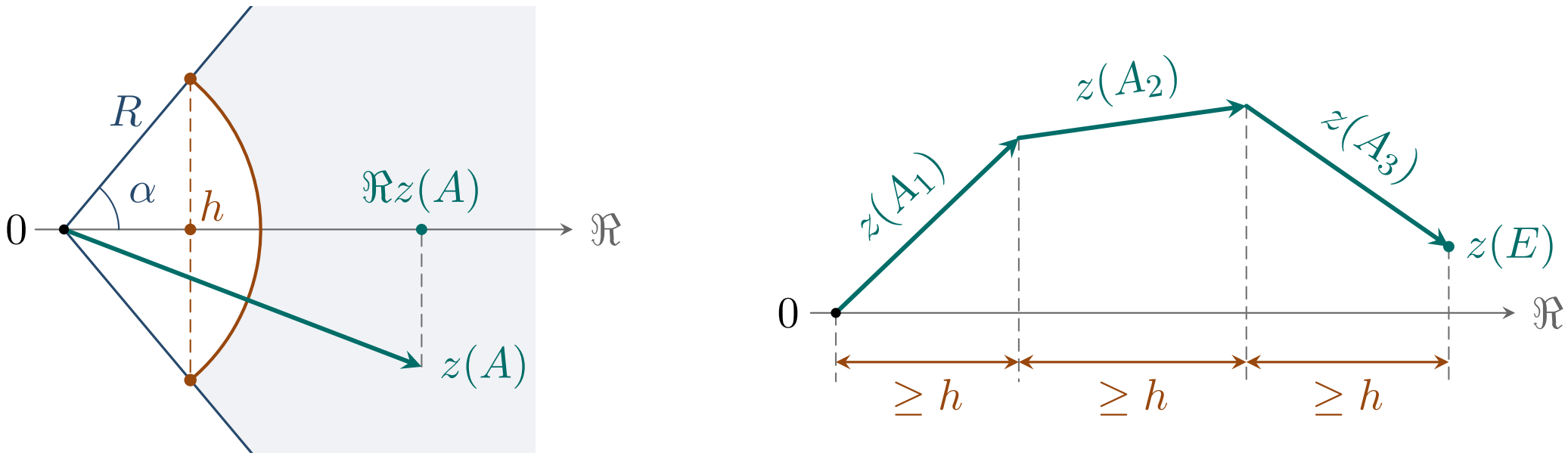

Fix a norm on $\Lambda_\bR$. By \cite[Definition~11.2 and Lemma~11.4]{BMS2016},
the support property is equivalent to the existence of a constant
$C>0$ such that $\|v(E)\|\le C|Z_\sigma(E)|$ for every
$\sigma$-semistable object $E$. For an interval $I$ of length
$w<1$, the \emph{strict} short exact sequences in $\cP_\sigma(I)$
are the exact triangles with all three terms in this category
\cite[Lemma~4.3]{bridgeland2007stability}. If $t$ is the midpoint
of $I$, then $\Re(e^{-i\pi t}Z_\sigma(-))$ is additive on such
sequences.
Each HN factor $A$ of $E\in\cP_\sigma(I)$ has phase $\phi$ with
$|\phi-t|\le w/2$. Thus by the support property
(\cref{fig:hn-projection}),
\[
  \Re(e^{-i\pi t}Z_\sigma(A))=|Z_\sigma(A)|\cos(\pi(\phi-t))
    \ge \frac{\cos(\pi w/2)}{C}\min_{0\ne u\in\Lambda}\|u\|>0.
\]
This bounds the length of any strict filtration of a fixed object.
In particular, the slicing is \emph{locally finite}, i.e., for some
$\eta>0$ and every $t\in\bR$ the category
$\cP_\sigma((t-\eta,t+\eta))$ has finite length for these sequences
\cite[Definition~5.7]{bridgeland2007stability}.

We will use the following form of Bridgeland's deformation theorem.

\begin{thm}[{\cite[Theorem~11.10 and Proposition~11.5(b)]{BMS2016}}]
\label{thm:deformation}
The map $\Stab_\Lambda(\frD)\to\Hom(\Lambda,\bC)$ sending a stability
condition to its central charge is a local homeomorphism. Each
connected component is a complex manifold of dimension $\rk\Lambda$
on which $d$ is finite. If $\sigma$ satisfies the support property
with respect to a quadratic form $Q$, then so does every stability
condition in a neighbourhood of $\sigma$.
\end{thm}

By local finiteness each slice has finite length. A \emph{Jordan--H\"older
filtration} in a slice is a finite filtration with stable quotients.
These quotients, the \emph{stable factors}, are unique up to
isomorphism and order. An object is \emph{polystable} if it is a
direct sum of stable objects of the same phase. Thus the associated
graded object, the direct sum of the stable factors, is the unique
polystable representative of the $S$-equivalence class up to
isomorphism. For an arbitrary object, when we refer to its stable factors, we mean the stable factors
of all of its HN factors.

For the proof of \cref{lm:mass-transform} it is important that the
constant $\delta$ below depend only on the phase and the bound on
the mass, once the stability condition is fixed.

\begin{lm}[Uniform control of factors]\label{lemma:uniform-factors}
  Let $\sigma_0\in\Stab_\Lambda(\frD)$.
  \begin{enumerate}
    \item\label{item:phase-gap} For every $M>0$ and $\phi\in\bR$,
    there is a $\delta>0$ such that any nonzero object $F$ with
    $m_{\sigma_0}(F)\le M$ and
    \[
      \phi-\delta<\phi^-_{\sigma_0}(F)\le\phi^+_{\sigma_0}(F)<\phi+\delta
    \]
    is $\sigma_0$-semistable of phase $\phi$.
    \item\label{item:uniform-factors} Let $\{E_u\}$ be a collection of
    $\sigma_0$-semistable objects of the same phase $\phi$ and bounded
    $\sigma_0$-mass. There is a neighbourhood $U$ of $\sigma_0$ such that
    for every $\tau\in U$ and every $u$, each $\tau$-HN factor of
    $E_u$ belongs to $\cP_{\sigma_0}(\phi)$, as do all its
    $\tau$-Jordan--H\"older factors. In particular, if all the $E_u$ are
    $\sigma_0$-stable, they remain stable throughout $U$.
  \end{enumerate}
\end{lm}
\begin{proof}
  By the support property, the class $w$ of each $\sigma_0$-HN
  factor of $F$ satisfies $\|w\|\le CM$. Thus only finitely many
  phases can occur in $[\phi-\tfrac12,\phi+\tfrac12]$. Choose
  $0<\delta<\tfrac12$ so that none of these phases other than $\phi$
  lies in $(\phi-\delta,\phi+\delta)$. This proves (i).

  For (ii), take $M$ to be a common bound for the $m_{\sigma_0}(E_u)$
  and choose $\delta$ as in (i) for $4M$. Suppose that
  $d(\sigma_0,\tau)<\min\{\delta/3,\log 2\}$. For any factor $F$
  as in (ii) we have
  \[
    m_{\sigma_0}(F)\le2m_\tau(F)\le2m_\tau(E_u)\le4M.
  \]
  Its $\tau$-phase differs from $\phi$ by less than $\delta/3$,
  whence $|\phi^\pm_{\sigma_0}(F)-\phi|<2\delta/3$. By (i),
  $F\in\cP_{\sigma_0}(\phi)$. If $E_u$ is simple in this slice, the
  filtration must be trivial. Compare \cite[Proposition~9.4]{briK3}
  for primitive Mukai vectors on a K3 surface.
\end{proof}

\subsection{Families of twisted complexes}\label{ssub:conventions}

For a $\bC$-scheme $T$ we write $\scX_T=\scX\times_\bC T$,
$X_T=X\times_\bC T$, and similarly for the other spaces below.
We also use the subscript $T$ for pullback to these products.
The morphism $\pi_T\colon\scX_T\to X_T$ is again a $\bmu_n$-gerbe.
Write $\rmD_\qc$ for the unbounded derived category of complexes
with quasi-coherent cohomology and $\rmD_{\perf}$ for its full
subcategory of perfect complexes, locally represented by bounded
complexes of vector bundles of finite rank.
By \cite[Theorem~5.4]{BerghSchnurer2021}, $\rmD_\qc(\scX_T)$
decomposes by weights. We denote its weight-$j$ summand by
$\rmD_\qc(\scX_T,j)$.

Let $g\colon\mathcal Y\to T$ be a flat morphism of finite
presentation from an algebraic stack. A complex
$E\in\rmD_\qc(\mathcal Y)$ is \emph{pseudo-coherent} if on smooth
affine charts it is locally represented by a bounded above complex
of finite free modules. It has \emph{Tor-amplitude in $[a,b]$ over
$T$} if $E\otimes^{\mathbf L}g^*F$ has cohomology only in $[a,b]$
for every quasi-coherent sheaf $F$ on $T$. We call $E$
\emph{$T$-perfect} if it is pseudo-coherent and locally of finite
Tor-amplitude over $T$. On smooth charts this is the scheme definition
of \cite[Definition~8.1]{BLMNPS2021}, equivalent to Lieblich's
\cite[Definition~2.1.1]{Lieblich2006complexes} by
\cite[Tag~0DI9]{stacks-project}. Throughout we follow the numbering
of the published version of \cite{BLMNPS2021}.

Relative perfection is preserved by tensoring with a line bundle and
by derived pullback along any $T'\to T$
\cite[Tags~0DI4 and~0DI5]{stacks-project}. We write $E_t$ for the
derived restriction to the fibre over $t\in T$ with residue field
$k(t)$, and $E_{\bar t}$ for its pullback to a geometric point
$\bar t$ over $t$.

To apply the results of \cite{BLMNPS2021} to these families, we
embed $\rmD^b(\scX,1)$ in the derived category of a Brauer--Severi
variety.

\subsection{The Brauer--Severi embedding}\label{sub:BS-embedding}

For the smooth spaces and gerbes over $T$ considered here,
$T$-perfection is equivalent to perfection. Indeed, on affine
\'etale charts a smooth ring map is flat and its fibres have finite
global dimension bounded locally by the relative dimension. Apply
\cite[Tags~0DI2 and~068X]{stacks-project}.

Under the Morita equivalence of \cref{sub:preBr}, $T$-perfect
complexes of weight one on $\scX_T$ therefore correspond to perfect
complexes of right $\mathscr A_T$-modules on $X_T$, or equivalently
of left $(\mathcal A_\cU)_T$-modules. This identification commutes
with base change in $T$, as can be checked \'etale locally.

Let $p\colon P\to X$ be a Brauer--Severi variety of relative
dimension $m-1$ and class $\alpha$ in the convention of \cref{sub:pb}.
Write $P_\scX=P\times_X\scX$ and denote the projections by
$q\colon P_\scX\to P$ and $\rho\colon P_\scX\to\scX$.

The $\bG_m$-gerbe of trivializations of $P$, whose objects over
$U\to X$ are vector bundles on $U$ together with an identification
of their bundles of lines with $P\times_X U$, has class $\alpha$.
We may therefore identify it, respecting the band, with the gerbe
obtained from $\scX$ by extending the band along
$\bmu_n\hookrightarrow\bG_m$
\cite[Theorem~3.11 and Remark~6.1]{BerghSchnurer2021}. Pullback
along the resulting morphism from $\scX$ induces an equivalence on
complexes of weight $j$ for each $j\in\bZ$
\cite[Proposition~5.7]{BerghSchnurer2021}.

Pulling back the tautological bundle gives a vector bundle $\mathcal V$
of weight one on $\scX$ whose bundle of lines is $P_\scX$
\cite[(6.1)]{BerghSchnurer2021}. The tautological subbundle
$\cO(-1)\subset\rho^*\mathcal V$ has weight one, so its dual
$\cO(1)$ and the powers $\cO(j)=\cO(1)^{\otimes j}$ have weights
$-1$ and $-j$, respectively. In particular, $p^*\alpha=0$
\cite[Lemma~2.7]{HP24}. Bernardara uses the quotient
$\rho^*\mathcal V^\vee\twoheadrightarrow\cO(1)$ in his local description
\cite[Theorem~4.1 and Lemma~4.3]{bernardara2009semiorthogonal}.
Since $\mathcal V^\vee$ has weight $-1$, his class
$\alpha_{\mathrm{Ber}}$ corresponds to $-\alpha$ and his twist
$\alpha_{\mathrm{Ber}}^{-j}$ to $j\alpha$
\cite[Remark~6.4]{BerghSchnurer2021}.

Fix a line bundle $\cM$ of weight $-j$ on $P_\scX$. For each
$\bC$-scheme $T$ define
\[
  \Psi_T\colon\rmD_\qc(\scX_T,j)\longrightarrow\rmD_\qc(P_T),
  \qquad q_T^*\Psi_T(E)\simeq\rho_T^*E\otimes\cM_T.
\]
The right-hand side has weight zero, so it descends uniquely along
$q_T$ by \cite[Proposition~5.7]{BerghSchnurer2021}.
We set $\Psi=\Psi_{\Spec\bC}$.
The bundle $\cM\otimes\cO(-j)$ also has weight zero, whence
$\cM\simeq\cO(j)\otimes q^*L$ for some line bundle $L$ on $P$.
Up to tensoring by $L_T$, $\Psi_T$ is the fully faithful functor of
\cite[Theorem~6.2, (6.2)]{BerghSchnurer2021}. For bounded coherent
complexes over $\bC$ this recovers Bernardara's embedding
\cite[Lemma~4.3 and Theorem~4.4]{bernardara2009semiorthogonal}.

\begin{lm}[Brauer--Severi embedding]\label{lem:BS-embedding}
The functor $\Psi_T$ is fully faithful, with right and left adjoints
\begin{align*}
 \Psi_T^R(G)&=\rmR\rho_{T*}(q_T^*G\otimes\cM_T^{-1}),\\
 \Psi_T^L(G)&=\rmR\rho_{T*}(q_T^*G\otimes\cM_T^{-1}\otimes\omega_{\rho_T})[m-1].
\end{align*}
All three functors commute with base change in $T$ and preserve
$T$-perfect objects. Here $\omega_{\rho_T}$ is the relative
canonical bundle. In particular $\Psi$ induces an admissible
embedding $\rmD^b(\scX,j)\hookrightarrow\rmD^b(P)$, i.e., one
having both adjoints.
\end{lm}
\begin{proof}
If $m=1$, we identify $(P_\scX)_T$ with $\scX_T$ via the
isomorphism $\rho_T$. Both displayed functors then reduce to
$G\mapsto q_T^*G\otimes\cM_T^{-1}$, the inverse of $\Psi_T$ by
descent in weight zero. These operations preserve $T$-perfection
and commute with base change. We may thus assume $m\ge2$.

It remains to check the adjoints and their behaviour in families.
The formula for $\Psi_T^R$ follows by adjunction and descent in
weight zero. Both displayed functors take values in weight $j$
by \cite[Proposition~5.6]{BerghSchnurer2021}.

The projective bundle $\rho_T$ is representable, quasi-compact
and separated, hence \emph{concentrated}, i.e., quasi-compact and
quasi-separated with finite cohomological dimension after every
base change by a quasi-compact quasi-separated algebraic stack
\cite[Definition~2.4 and Lemma~2.5(3)]{HallRydh2017}.
The projection formula and Tor-independent base change thus hold
on $\rmD_\qc$ by \cite[Corollaries~4.12 and~4.13]{HallRydh2017}.
Since $\rho_T$ is flat, this gives arbitrary base change in $T$.
On \'etale charts, $\rmR\rho_{T*}$ preserves perfect complexes by
\cite[Tag~0B91(1)]{stacks-project}. The other operations, including
descent in weight zero, preserve perfection and commute with base
change.

In a \emph{semiorthogonal decomposition}
$\frD=\langle\frD_1,\ldots,\frD_s\rangle$ we have
$\Hom(\frD_i,\frD_j)=0$ for $i>j$, and every object has a
filtration by triangles with successive factors in
$\frD_s,\ldots,\frD_1$, in that order. Taking the factor in
$\frD_i$ defines the $i$-th projection functor
\cite[Definition~3.1 and Remark~3.2]{BLMNPS2021}.

For the left adjoint, tensor the decomposition of
\cite[Theorem~6.2, (6.3)]{BerghSchnurer2021} starting at $j$
by $L_T$. Its first component is the image of $\Psi_T$.
Since $P_\scX$ parametrizes lines in $\mathcal V$, the relative Euler
sequence gives $\omega_{\rho_T}\simeq
\cO(-m)\otimes\rho_T^*\det(\mathcal V_T^\vee)$. Projective bundle
cohomology \cite[Tag~01XX]{stacks-project} therefore gives
\[
  \rmR\rho_{T*}\omega_{\rho_T}[m-1]\simeq\cO_{\scX_T},
  \qquad
  \rmR\rho_{T*}\bigl(\omega_{\rho_T}(i)\bigr)=0
  \quad(1\le i<m).
\]
These identities are compatible with changes of trivialization.
By the projection formula, $\Psi_T^L\Psi_T\simeq\mathrm{id}$ and
$\Psi_T^L$ vanishes on the remaining components. It therefore
computes the projection onto the first component, as required.
\end{proof}

We now take $j=1$ and $\cM=\cL^{-1}$ for a fixed line bundle
$\cL$ of weight one on $P_\scX$. We identify
$\cD=\rmD^b(X,\alpha)$ with $\Psi(\rmD^b(\scX,1))\subset\rmD^b(P)$.
To study moduli of twisted objects we need to know which families
on $P$ come from families of twisted objects on $X$. We shall see
that this can be checked on the fibres, even over a nonreduced base.

\subsubsection{Base change of the twisted component}
Up to tensoring by a line bundle, $\cD$ is a component of the
Brauer--Severi decomposition
\cite[Theorem~6.2 and Corollary~6.5]{BerghSchnurer2021}.
To apply \cite[Theorem~3.17]{BLMNPS2021}, we consider the
semiorthogonal decomposition
\[
  \rmD^b(P)=\langle\cD,{}^\perp\cD\rangle,\qquad
  {}^\perp\cD=\{F\in\rmD^b(P):\Hom(F,D)=0\text{ for all }D\in\cD\}.
\]
Indeed, by \cref{lem:BS-embedding}, the unit of adjunction gives
for each $G\in\rmD^b(P)$ an exact triangle
\[
  K_G\longrightarrow G\longrightarrow\Psi\Psi^L(G)
       \longrightarrow K_G[1]
\]
with $K_G\in{}^\perp\cD$. The decomposition is \emph{strong}, i.e.,
the inclusion of each component has a right adjoint
\cite[Definition~3.5]{BLMNPS2021}. For $\cD$ this follows from
\cref{lem:BS-embedding}. The right adjoint for the other component
is $G\mapsto K_G$, as we see by applying $\Hom(F,-)$ to the
triangle for $F\in{}^\perp\cD$.

Recall that a functor has \emph{cohomological amplitude} $[a,b]$ if it takes
complexes with cohomology in $[p,q]$ to complexes with cohomology
in $[p+a,q+b]$ for all $p\le q$ \cite[Definition~3.7]{BLMNPS2021}.
By the formulae of \cref{lem:BS-embedding}, $\Psi\Psi^L$ and
$\Psi\Psi^R$ have amplitudes $[1-m,0]$ and $[0,m-1]$, respectively.
Indeed, pullback, tensoring by a line bundle and descent in weight
zero are exact here, and $\rho$ has cohomological dimension $m-1$.
The triangle then gives finite cohomological amplitude for
$G\mapsto K_G$ as well.

Thus both projections have finite cohomological amplitude.
For $T$ affine, \cite[Theorem~3.17, (3.9) and~(3.12)]{BLMNPS2021}
therefore gives the base change $\cD_T\subset\rmD^b(P_T)$ of
$\cD$. Here $\rmD^b(P_T)$ denotes the category of pseudo-coherent
complexes with bounded cohomology.

\begin{lm}\label{lem:twisted-families}
\begin{enumerate}
  \item If $T$ is affine, $\Psi_T$ induces an equivalence
  \[
    \rmD_{\perf}(\scX_T,1)\xrightarrow{\ \sim\ }
      \cD_T\cap\rmD_{\perf}(P_T).
  \]
  \item Let $T$ be any $\bC$-scheme and $G$ a $T$-perfect complex
  on $P_T$. The locus
  \[
    U=\{t\in T:G_t\in\cD_{k(t)}\}
  \]
  is open. A morphism $T'\to T$ factors through $U$ if and
  only if the pullback $G_{T'}$ is of the form $\Psi_{T'}(E)$
  for a $T'$-perfect complex $E$ of weight one on $\scX_{T'}$.
  In this case $E\simeq\Psi_{T'}^R(G_{T'})$.
\end{enumerate}
\end{lm}
\begin{proof}
For (i), the exterior products $A\boxtimes B$ of perfect complexes
on $P$ and $T$ generate $\rmD_{\perf}(P_T)$ as a triangulated
category up to direct summands \cite[Proposition~3.15(1)]{BLMNPS2021}.
Here $A\boxtimes B$ denotes the tensor product of the two pullbacks.
By \cref{lem:BS-embedding} and the projection formula,
\[
   \Psi_T\Psi_T^R(A\boxtimes B)\simeq(\Psi\Psi^R A)\boxtimes B.
\]
Thus the image of $\Psi_T$ on perfect complexes is generated in
the same sense by the $D\boxtimes B$ with $D\in\cD$. This is
precisely the perfect part of $\cD_T$. Since $T$ is affine,
$\cO_T$ generates $\rmD_{\perf}(T)$ up to direct summands, so
the pullbacks of the objects of $\cD$ suffice.

For (ii), we argue as in \cite[Lemma~9.3]{BLMNPS2021}.
Consider the counit
\[
   \Psi_T\Psi_T^R(G)\longrightarrow G.
\]
By (i) over $k(t)$ and \cref{lem:BS-embedding}, its restriction
to $P_{k(t)}$ is an isomorphism if and only if $t\in U$.
Its cone is perfect, so by derived Nakayama the complement of
$U$ is the image of the support of the cone under $P_T\to T$.
This image is closed by properness. Since the counit commutes
with base change and vanishing can be checked after extending
the residue field, the corresponding open set for $G_{T'}$ is
the inverse image of $U$. Thus the counit for $G_{T'}$ is an
isomorphism precisely when $T'\to T$ factors through $U$.
\end{proof}

\subsubsection{The stack of twisted complexes}
We now use \cref{lem:twisted-families} to describe the stack
in which we shall consider semistable objects of fixed class and
phase. Following \cite[Definition~8.5]{BLMNPS2021},
we call a $T$-perfect complex $E$ of weight one on $\scX_T$
\emph{universally gluable} if
\[
  \Ext^i(E_{\bar t},E_{\bar t})=0
  \quad\text{for all geometric points }\bar t\text{ of }T
  \text{ and all }i<0.
\]
Write $\rmD^{\pug}_\scX(T)$ for the groupoid of such complexes.
We use the same condition for families on $P$ and denote
Lieblich's stack of universally gluable perfect complexes on $P$
by $\cM_{\pug}(P)$ \cite[Theorem~4.2.1]{Lieblich2006complexes}.

\begin{prop}\label{prop:twisted-stack}
The functors $\Psi_T$ induce an equivalence
\[
  \rmD^{\pug}_\scX\xrightarrow{\ \sim\ }\cM_{\pug}(\cD)
  \ \subseteq\ \cM_{\pug}(P),
\]
where $\cM_{\pug}(\cD)$ is the open substack of families $G$
on $P_T$ such that $G_t\in\cD_{k(t)}$ for every $t\in T$.
In particular, $\rmD^{\pug}_\scX$ is an algebraic stack locally
of finite presentation over $\bC$ with quasi-affine diagonal
of finite presentation.
\end{prop}
\begin{proof}
For a $T$-perfect complex $G$ on $P_T$, the fibrewise condition
on negative self-extensions agrees with Lieblich's definition
when $T$ is locally Noetherian
\cite[Definition~2.1.8 and Proposition~2.1.9]{Lieblich2006complexes}.
For arbitrary $T$, let $h\colon P_T\to T$ be the projection.
The complex $\rmR h_*(G^\vee\otimes G)$ is perfect and its
formation commutes with base change \cite[Tag~0B91(1)]{stacks-project}.
Thus we may test the vanishing over $k(t)$ or over its algebraic
closure. It is equivalent to this complex having nonnegative
Tor-amplitude \cite[Tag~068V]{stacks-project}, i.e., having no
negative cohomology after any base change.

By \cref{lem:BS-embedding}, $\Psi_T$ commutes with restriction
to geometric fibres and is fully faithful there. Hence it preserves
and reflects universal gluability. Now \cref{lem:twisted-families}(ii)
identifies its essential image and gives the inverse $\Psi_T^R$
on families. By \cite[Definition~9.1 and Proposition~9.2]{BLMNPS2021},
$\cM_{\pug}(\cD)$ is open in $\cM_{\pug}(P)$ and locally of finite
presentation over $\bC$. The assertion about the diagonal follows
from the corresponding assertion for $\cM_{\pug}(P)$
\cite[Tag~0DPW]{stacks-project}.
\end{proof}

To see how we shall use \cref{prop:twisted-stack}, let
$\sigma=(\frA,Z)$ be a numerical stability condition on
$\rmD^b(X,\alpha)$. Since $\Psi$ preserves the Euler pairing,
we identify $\Kn(\scX,1)$ with $\Kn(\cD)$. Under this identification,
$\sigma$ corresponds to $\Psi(\sigma)=(\Psi(\frA),Z\circ\Psi^{-1})$
on $\cD$. Every semistable object belongs to a shift of the heart,
so it has no negative self-extensions. Thus, for fixed $v$ and
$\phi$, the equivalence of stacks identifies the $\sigma$-semistable
objects of class $v$ and phase $\phi$ with the $\Psi(\sigma)$-semistable
objects of the same class and phase.

\section{Determinantal line bundles and the Bayer--Macr\`i class}
\label{sec:determinantal}

Our first aim is to construct the Bayer--Macr\`i class on the good
moduli space of semistable twisted objects. Following the second author
\cite[Proposition~4.2 and Lemmas~5.2--5.3]{taj}, we descend determinant
line bundles by imposing orthogonality to the stable factors.
The resulting numerical map is defined over $\bQ$, so extending
scalars allows us to treat arbitrary central charges without
deforming the stability condition.

Let $X$ be a smooth projective complex variety, $\alpha\in\Br(X)$,
and $\pi\colon\scX\to X$ a $\bmu_n$-gerbe representing $\alpha$ as
in \cref{sub:preBr}. Put
\[
  \cD=\rmD^b(X,\alpha)=\rmD^b(\scX,1),\qquad
  L=\Kn(X,\alpha)=\Kn(\scX,1).
\]
We identify $\cD$ with its image in $\rmD^b(P)$ under the weight-one
embedding $\Psi$ of \cref{sub:BS-embedding}. Write $[E]\in L$ for
the numerical class of $E\in\cD$. Let $\sigma=(Z,\cP)$ be a
numerical stability condition on $\cD$ satisfying the support
property with respect to $L$.

\subsection{Fixed-phase moduli stacks}\label{sub:fixed-phase-general}

We begin with a consequence of the work of Halpern-Leistner and
Robotis \cite[Theorem~2.35 and Proposition~2.41(1),(3)]{HLR25}.
To obtain a proper good moduli space it suffices to bound
$\dim_\bC\Hom(G,E)$ in terms of the mass of $E$ for some fixed
classical generator $G$.

\begin{prop}[Fixed-phase moduli spaces]\label{prop:fixed-phase}
Suppose there exist a classical generator $G$ of $\cD$ and a
function $f\colon\bR_{>0}\to\bZ_{\ge0}$ such that
\[
   \dim_\bC\Hom(G,E)\le f(m_\sigma(E))
   \qquad\text{for every }0\ne E\in\cD.
\]
Then for each $0\ne v\in L$ and $\phi\in\bR$, the objects of class $v$
in $\cP(\phi)$ are the complex points of an open substack
$\cM_\sigma(v,\phi)\subset\rmD^{\pug}_\scX$. This stack is of finite
type over $\bC$ and admits a good moduli space $M_\sigma(v,\phi)$
proper over $\bC$.
\end{prop}

\begin{proof}
By \cref{lem:BS-embedding}, $\cD$ is an admissible subcategory of
$\operatorname{Perf}(P)$, so the induced dg enhancement is smooth,
proper and idempotent complete
\cite[Definition~5.16 and Remark~5.17]{bergh-lunts-schnurer}.
For any commutative $\bC$-algebra $R$, tensoring the adjunction
$\Psi\dashv\Psi^R$ with $\operatorname{Perf}(R)$ gives an equivalence
\[
  \cD\otimes_\bC\operatorname{Perf}(R)
  \simeq\operatorname{Perf}(\scX_R,1).
\]
Indeed, by \cite[Example~2.18]{HLR25} and \cref{lem:twisted-families}(i),
both sides identify with the subcategory of $\operatorname{Perf}(P_R)$
generated up to direct summands by pullbacks of objects of $\Psi(\cD)$.
This identification commutes with base change. Thus the classical
truncation of the moduli stack in \cite[\S2.4]{HLR25} restricts to
$\rmD^{\pug}_\scX$ on the universally gluable locus.

Since $\sigma$ is numerical, it is locally constant by
\cite[Example~2.29]{HLR25}. The auxiliary bound on $G$ is automatic
over a field \cite[(10) and Remark~2.36]{HLR25}. Our hypothesis is precisely
condition~(1) of \cite[Theorem~2.35]{HLR25}, since a field finitely
generated as a $\bC$-algebra is $\bC$. Hence condition~(2) holds.

We may assume $Z(v)\in\bR_{>0}e^{i\pi\phi}$, since otherwise the
stack is empty. In the heart $\cP((\phi-1,\phi])$ the semistable
objects of class $v$ then have phase $\phi$. By
\cite[Proposition~2.41(1),(3) and its proof]{HLR25}, their locus
is open, quasi-compact and locally of finite presentation. Its
classical truncation is therefore of finite type and admits a proper
good moduli space by the same proposition. It lies in the universally
gluable locus since objects of the heart have no negative
self-extensions, even after field extension \cite[Lemma~2.30]{HLR25}.
\end{proof}

For the rest of this section fix $0\ne v\in L$ and $\phi\in\bR$.
We assume only the conclusion of \cref{prop:fixed-phase} for this
pair. We suppress $\phi$ in $\cM_\sigma(v)$ and $M_\sigma(v)$ and,
when $\sigma$ is fixed, write $\pi_v\colon\mathfrak M(v)\to M(v)$
for the good moduli space morphism. Along paths on which $Z(v)\ne0$
we choose its phase continuously.

By \cref{prop:twisted-stack}, $\rmD^{\pug}_\scX$ is locally of finite
type over $\bC$ with quasi-affine diagonal of finite presentation. Its
complex points are dense in every locally closed subset
\cite[Tags~06G1 and~06G2]{stacks-project}, so they determine any
open substack.

In particular, a relatively perfect family of weight one over a
finite type $\bC$-scheme belongs to $\mathfrak M(v)$ as soon as its
closed fibres have class $v$ and lie in $\cP(\phi)$. Indeed, applying
\cite[Tag~0DLC(1)]{stacks-project} after the embedding of
\cref{lem:BS-embedding}, we see that the locus of universal
gluability is open. Since negative self-extensions vanish in
$\cP(\phi)$, this locus contains all closed points and hence is
the whole base. The same holds for the inverse image of $\mathfrak M(v)$.

Denote the universal family by
$\cE\in\rmD_\qc(\mathfrak M(v)\times\scX,1)$. For a morphism
$f\colon T\to\mathfrak M(v)$ the corresponding family is
$(f\times\id_\scX)^*\cE$. The weight here refers to $\scX$.
Scalar automorphisms of the objects parametrized by $\mathfrak M(v)$
also act on $\cE$ with weight one.

We shall use the two assertions of the following lemma to descend
line bundles and to compute their degrees, respectively.

\begin{lm}[Closed points and lifts of curves]\label{lm:closed-and-lifts}
The closed points of $\mathfrak M(v)$ are precisely the polystable
objects. Two complex points have the same image in $M(v)$ if and
only if their Jordan--H\"older graded objects are isomorphic.

For every morphism $g\colon C\to M(v)$ from a smooth projective
connected curve, there are a finite surjective morphism
$\nu\colon C'\to C$ from a smooth projective connected curve and
a morphism $f\colon C'\to\mathfrak M(v)$ such that
\begin{equation}\label{eq:finite-lift}
  \pi_v\circ f=g\circ\nu.
\end{equation}
\end{lm}

\begin{proof}
For an extension of $B$ by $A$ in $\cP(\phi)$ with class
$u\colon B\to A[1]$, the family $\operatorname{Cone}(tu)[-1]$
over $\bA^1$ specializes the extension to $A\oplus B$. Splitting
the successive extensions of a Jordan--H\"older filtration in this
way specializes each object to its associated graded object in
$\mathfrak M(v)$. Thus every closed point is polystable.

Conversely, let $E=\bigoplus_i S_i^{\oplus r_i}$ be polystable
with the $S_i$ pairwise nonisomorphic and stable. The unique closed
point $F$ of the fibre over $\pi_v(E)$ lies in the closure of $E$
\cite[Theorem~4.16(iv) and Proposition~9.1]{Alper2013Good}.
By semicontinuity \cite[Tags~0B91(1) and~0BDI(2)]{stacks-project},
$\dim_\bC\Hom(S_i,F)\ge r_i$. As $F$ is polystable, this dimension
is the multiplicity of $S_i$ in $F$. Thus $F\simeq E\oplus E'$
with $E'\in\cP(\phi)$ and $Z(E')=Z(F)-Z(E)=0$, so $E'=0$.
Hence $E$ is closed, and uniqueness of the closed point in each
fibre gives the assertion about $S$-equivalence.

The lift \eqref{eq:finite-lift} follows from
\cite[Lemma~3.4 and its proof]{taj}, where $C'$ is the normalization
of $C$ in a finite extension of its function field.
\end{proof}

\subsection{Determinants and descent}\label{sub:det-descent}

For $j\in\bZ$, write $\rmK(\scX,j)$ for the Grothendieck group of
$\rmD^b(\scX,j)$ and $\Kn(\scX,j)$ for its numerical quotient.
We pair classes of opposite weights. For $y\in\rmK(\scX,1)$ and
$x\in\rmK(\scX,-1)$ their derived tensor product $y\cdot x$
has weight zero, and we set
\begin{equation}\label{def:mixed-pairing}
  \chi(y\cdot x)\coloneqq\chi(\scX,y\otimes x).
\end{equation}
By \cref{lemma:euler-geometric} and multiplicativity of the normalized
Chern character,
\begin{equation}\label{eq:mixed-pairing}
  \chi(y\cdot x)=\int_X\ch(y)\ch(x)\Td_X.
\end{equation}
Since $\chi(y\cdot x)=\chi(x^\vee,y)$ and duality identifies
$\Kn(\scX,-1)$ with $\Kn(\scX,1)$, this pairing is perfect on
$\Kn(\scX,1)_\bQ\times\Kn(\scX,-1)_\bQ$ by \cref{prop:Knum}.
Classes of weight zero act on both groups by multiplication.

Let $\mathcal S$ be an algebraic stack of finite type over $\bC$,
let $\cE_{\mathcal S}\in\rmD_\qc(\mathcal S\times\scX,1)$ be
$\mathcal S$-perfect, and write $p,q$ for the projections to
$\mathcal S$ and $\scX$. For a vector bundle $W$ of weight $-1$,
the complex $\cE_{\mathcal S}\otimes q^*W$ has weight zero and
descends to a perfect complex on $\mathcal S\times X$. Its derived
pushforward to $\mathcal S$ is perfect and commutes with base change.
Taking the determinant, i.e., locally the alternating tensor product
of the determinants of the terms of a bounded locally free complex,
we set
\[
  \lambda_{\cE_{\mathcal S}}(W)
  \coloneqq\det\rmR p_*(\cE_{\mathcal S}\otimes q^*W)\in\Pic(\mathcal S).
\]
By additivity of the determinant and the resolution property of
$\scX$, this construction induces a homomorphism
\[
  \lambda_{\cE_{\mathcal S}}\colon\rmK(\scX,-1)\longrightarrow\Pic(\mathcal S),
\]
which we call the \emph{twisted Donaldson morphism}. For the untwisted
construction on a moduli stack, see \cite[\S4.1, final display]{taj}.

To check the base change assertion we work on a smooth atlas of
$\mathcal S$. After descent in weight zero, perfectness and base
change for the pushforward follow from \cite[Tag~0B91(1)]{stacks-project}.
The determinant is additive and commutes functorially with pullback
\cite[Definition~4 and Theorem~2]{KnudsenMumford1976}. Thus the
identifications on the atlas satisfy the cocycle condition, giving
compatibility with base change on $\mathcal S$
(cf.\ \cite[Lemma~8.1.2(ii)]{HL2010} for flat families of sheaves).

For $x\in\rmK(\scX,-1)$ we apply this construction to the universal
family $\cE$ on $\mathfrak M(v)\times\scX$. To see when
$\lambda_\cE(x)$ descends to $M(v)$, we compute the action of the
stabilizer on its fibre at a closed point.

\begin{lm}[{cf.~\cite[Proposition~4.2]{taj}}]\label{lemma:stabilizer-action}
Let $E=\bigoplus_i S_i^{\oplus r_i}$ be a polystable object of
$\mathfrak M(v)$ with the $S_i$ pairwise nonisomorphic and stable.
For $x\in\rmK(\scX,-1)$, the action of
$\operatorname{Aut}(E)=\prod_i\GL_{r_i}(\bC)$ on the fibre of
$\lambda_\cE(x)$ at $E$ is given by the character
\[
  (g_i)_i\longmapsto\prod_i\det(g_i)^{\chi(S_i\cdot x)}.
\]
\end{lm}

\begin{proof}
Schur's lemma gives the stated automorphism group. For a vector
bundle $W$ of weight $-1$, each $S_i\otimes W$ has weight zero
and descends to $X$. Thus the calculation in
\cite[Proposition~4.2]{taj} gives the exponent $\chi(S_i\cdot[W])$.
The formula follows by additivity.
\end{proof}

\begin{cor}[{cf.~\cite[proof of Lemma~5.2]{taj}}]\label{cor:descent}
  Suppose $x\in\rmK(\scX,-1)$ satisfies $\chi(S\cdot x)=0$ for
  every stable factor $S$ of an object of $\mathfrak M(v)$.
  Then $\lambda_\cE(x)$ descends to a line bundle $L_x$ on $M(v)$,
  unique up to isomorphism. For every $k\ge0$, pullback induces
  an isomorphism
  \[
    \pi_v^*\colon\rmH^0(M(v),L_x^{\otimes k})
    \xrightarrow{\ \sim\ }
    \rmH^0(\mathfrak M(v),\lambda_\cE(x)^{\otimes k}).
  \]
\end{cor}

\begin{proof}
  By \cref{lm:closed-and-lifts,lemma:stabilizer-action}, the stabilizers
  at closed points act trivially on the fibres of $\lambda_\cE(x)$.
  Alper's descent theorem \cite[Theorem~10.3]{Alper2013Good} gives
  existence and uniqueness of $L_x$. The assertion about sections
  follows from $\pi_{v*}\pi_v^*L_x^{\otimes k}\simeq L_x^{\otimes k}$
  \cite[Proposition~4.5]{Alper2013Good}.
\end{proof}

\subsection{The numerical class}\label{sub:numerical-bm}

Bayer and Macr\`i \cite[Theorem~4.1]{BMprojectivity} associate a nef
divisor class to a family of semistable objects of fixed class and
phase over a proper base. Under the hypotheses of
\cite[Theorem~21.25]{BLMNPS2021} this class descends to the good
moduli space. We give a construction using the twisted Donaldson
morphism.

Two line bundles on $\mathfrak M(v)$ are numerically equivalent if
their pullbacks along every morphism from a smooth projective curve
have the same degree. Let us compute this degree for $\lambda_\cE(x)$
without assuming $\chi(v\cdot x)=0$ as in
\cite[Definition~4.3]{BMprojectivity}.

\begin{lm}[{cf.~\cite[Proposition~4.4]{BMprojectivity}}]\label{lemma:donaldson-degree}
  Let $f\colon C\to\mathfrak M(v)$ be a morphism from a smooth
  projective connected curve. Write $p_C,q_C$ for the projections
  from $C\times\scX$ to $C$ and $\scX$, respectively. The family
  $\cE_C=(f\times\id_\scX)^*\cE$ defines the Fourier--Mukai functor
  \[
    \Phi_f\colon\rmD^b(C)\to\rmD^b(\scX,1),\qquad
    F\longmapsto\rmR q_{C*}(\cE_C\otimes p_C^*F).
  \]
  For every $x\in\rmK(\scX,-1)$ we have
  \[
    \deg f^*\lambda_\cE(x)
    =\chi\bigl(\Phi_f(\cO_C)\cdot x\bigr)-\chi(\cO_C)\,\chi(v\cdot x).
  \]
  In particular, the numerical class of $\lambda_\cE(x)$ depends
  only on the image of $x$ in $\Kn(\scX,-1)$.
\end{lm}

\begin{proof}
  By additivity we may take $x=[W]$ for a vector bundle $W$ of
  weight $-1$. Set $V=\rmR p_{C*}(\cE_C\otimes q_C^*W)$.
  By base change, $\det V\simeq f^*\lambda_\cE(x)$ and
  $\rk V=\chi(v\cdot x)$. Applying Riemann--Roch on $C$ term by
  term \cite[Tags~0AYR and~0DJ5]{stacks-project} gives
  \[
    \deg\det V=\chi(C,V)-\rk V\,\chi(\cO_C).
  \]
  Since $\Phi_f(\cO_C)=\rmR q_{C*}\cE_C$, the projection formula
  \cite[Lemma~2.5(3) and Corollary~4.12]{HallRydh2017} gives
  $\chi(C,V)=\chi\bigl(\Phi_f(\cO_C)\cdot x\bigr)$.
\end{proof}

Write $L_\bR^\vee=\Hom_\bR(L_\bR,\bR)$ and extend $Z$ to $L_\bR$
by linearity.
Suppose $\mathfrak M(v)$ is nonempty and let $\Gamma\subset L$
consist of the classes of the stable factors of its objects.
Their masses are bounded by $|Z(v)|$, so $\Gamma$ is finite by
the support property. In view of \cref{cor:descent} we put
\[
  A_\sigma(v)=\{\xi\in L_\bR^\vee\mid\xi(a)=0\text{ for all }a\in\Gamma\}.
\]
This subspace is defined over $\bQ$, and every element vanishes
on $v$. Since all stable factors have phase $\phi$, it contains
the normalized functional of \cite[\S5.1, before Theorem~5.1]{taj},
\[
  d_\sigma(v)\colon y\longmapsto\Im\!\left(-\frac{Z(y)}{Z(v)}\right).
\]

For a proper algebraic space $M$, write $\rmN^1(M)_\bR$ for the
quotient of $\Pic(M)\otimes_\bZ\bR$ by numerical equivalence,
again tested on smooth projective curves. We denote the class of
a line bundle $L'$ by $[L']$.

\begin{prop}[Numerical determinant map]\label{prop:general-bm}
There is a unique real linear map
$D\colon A_\sigma(v)\to\rmN^1(M(v))_\bR$ such that for every
$\xi\in A_\sigma(v)$ and every $f\colon C\to\mathfrak M(v)$ as in
\cref{lemma:donaldson-degree},
\begin{equation}\label{eq:general-degree}
  \deg(\pi_v\circ f)^*D(\xi)=\xi([\Phi_f(\cO_C)]).
\end{equation}
In particular, $\ell_\sigma(v)\coloneqq D(d_\sigma(v))$ defines a
real numerical Cartier divisor class on $M(v)$, the
\emph{Bayer--Macr\`i class}.
\end{prop}

\begin{proof}
For a rational $\xi\in A_\sigma(v)$, the perfect pairing
\eqref{eq:mixed-pairing} gives, after clearing denominators,
$x\in\rmK(\scX,-1)$ and an integer $N>0$ such that
$\chi(y\cdot x)=N\xi(y)$ for all $y\in L$.
Since $\xi$ vanishes on $\Gamma$, $\lambda_\cE(x)$ descends to a
line bundle $L_x$ on $M(v)$ by \cref{cor:descent}. As $\xi(v)=0$,
\cref{lemma:donaldson-degree} gives \eqref{eq:general-degree}
for $D(\xi)=[L_x]/N$.

To see uniqueness, let $g\colon C\to M(v)$ be a morphism from a
smooth projective connected curve and choose a lift $f$ after a
finite cover $\nu\colon C'\to C$ as in \cref{lm:closed-and-lifts}.
Then
\[
  \deg g^*D(\xi)=\frac{\xi([\Phi_f(\cO_{C'})])}{\deg\nu}
\]
by \cite[Tag~0AYZ]{stacks-project}. These degrees determine the
numerical class, proving both independence of $x,N$ and
$\bQ$-linearity (cf.\ \cite[Lemma~5.3]{taj}). Since $A_\sigma(v)$
is defined over $\bQ$, we conclude by extending scalars.

For the normalized functional and a family $\cE_C$ inducing
$g\colon C\to M(v)$, we obtain
\[
  \deg g^*\ell_\sigma(v)
  =\Im\!\left(-\frac{Z([\rmR q_{C*}\cE_C])}{Z(v)}\right).
\]
Replacing $Z$ by $-Z/Z(v)$ gives the normalization of
\cite[Proposition and Definition~3.2]{BMprojectivity} and
\cite[Theorem~21.25 and its proof]{BLMNPS2021} whenever those
constructions apply.
\end{proof}

\section{Ampleness from a linear mass bound}\label{sec:mass-ampleness}

We retain the notation of \cref{sec:determinantal}. We now show
that a linear bound in \cref{prop:fixed-phase} suffices to prove
ampleness of the Bayer--Macr\`i class.

\begin{thm}[Ampleness of the Bayer--Macr\`i class]\label{thm:mass-ampleness}
Let $X$ be a smooth projective complex variety, $\alpha\in\Br(X)$
and $\sigma=(Z,\cP)$ a numerical stability condition on
$\cD=\rmD^b(X,\alpha)$ satisfying the support property with respect
to $L=\Kn(X,\alpha)$. Suppose that there exist a classical generator
$G$ of $\cD$ and a constant $C_G>0$ such that
\[
   \dim_\bC\Hom(G,E)\le C_G\,m_\sigma(E)
   \qquad\text{for every } E\in\cD.
\]
Then for every $0\ne v\in L$ and $\phi\in\bR$, the open stack
$\cM_\sigma(v,\phi)$ of \cref{prop:fixed-phase} is of finite type
and its good moduli space $M_\sigma(v,\phi)$ is a projective scheme.
If the stack is nonempty, $\ell_\sigma(v)$ is ample.
\end{thm}

Taking $f(t)=\lceil C_Gt\rceil$ in \cref{prop:fixed-phase} gives
the stacks and their proper good moduli spaces for all nonzero
classes and all phases. Fix a phase $\phi$. For every stable
$S\in\cP(\phi)$ there is a constant $C_S>0$ such that
\begin{equation}\label{eq:stable-mass-hom}
  \dim_\bC\Hom(S,W)\le C_S\,m_\sigma(W)
  \qquad\text{for every } W\in\cD.
\end{equation}
Indeed, since $G$ classically generates $\cD$, the bound holds for
every $S\in\cD$, with a constant depending on $S$, by
\cite[Definition~2.7 and Lemma~2.8(1)]{HLR25}.

We first deal with direct sums in $\cP(\phi)$. We then estimate the
mass of the integral transform of a line bundle on a curve and use
this estimate to bound the multiplicity of the curve at a stable point.

\subsection{Direct sums in a fixed slice}\label{sub:finite-sums}
For $0\ne u\in L$, write $M_\sigma(u)=M_\sigma(u,\phi)$ and
$\cM_\sigma(u)=\cM_\sigma(u,\phi)$. Denote by $M_\sigma(u)^{\st}$
the locus represented by stable objects and by
$\cM_\sigma(u)^{\st}$ the substack of stable objects.

\begin{lm}[Finite direct sums]\label{lm:finite-sums}
Let $a,b$ be classes of nonzero objects in $\cP(\phi)$ and set $u=a+b$.
Direct sum induces a finite morphism
\[
  s_{a,b}\colon M_\sigma(a)\times M_\sigma(b)\longrightarrow M_\sigma(u).
\]
For fixed $u$ there are only finitely many such decompositions,
and the images of the $s_{a,b}$ cover precisely the complement of
$M_\sigma(u)^{\st}$. In particular, the stable locus is open.
Its inverse image under the good moduli space morphism
$\pi_u\colon\cM_\sigma(u)\to M_\sigma(u)$ is $\cM_\sigma(u)^{\st}$.
\end{lm}

\begin{proof}
Direct sum preserves relative perfection and the slice $\cP(\phi)$
on closed fibres. Applying the criterion of
\cref{sub:fixed-phase-general} on finite type atlases gives a
morphism of stacks. Since the product of two good moduli space
morphisms is again a good moduli space morphism, universality gives
$s_{a,b}$ \cite[Lemma~4.15 and Theorem~6.6]{Alper2013Good}.

The source is proper and the target separated, so $s_{a,b}$ is
proper. By \cref{lm:closed-and-lifts}, the complex points of a fibre
over a closed point are obtained by partitioning the stable summands
of the corresponding polystable object, with their multiplicities,
into two groups of classes $a$ and $b$. There are only finitely many
such partitions. Since the fibre is of finite type over $\bC$, its
underlying space is finite.
It follows from \cite[Tag~0A4W]{stacks-project} that $s_{a,b}$ is
finite over a neighbourhood of every closed point, hence finite.

Since $a$ and $b$ have the same phase,
$|Z(a)|+|Z(b)|=|Z(u)|$. The support property therefore bounds both
classes in the lattice $L$, giving only finitely many decompositions
of $u$. The union of the images is closed, and its complex points
are exactly the polystable objects with at least two stable summands.
The last assertion follows because the $S$-equivalence class of a
stable object consists of a single isomorphism class.
\end{proof}

\subsection{Transforms of line bundles on a curve}\label{sub:mass-curve}

In this and the next subsection, fix a class $v$ for which
$\cM_\sigma(v)$ is nonempty. Put $c=|Z(v)|$. Replacing $Z$ by
$-Z/Z(v)$ and $\cP(\psi)$ by $\cP(\psi+\phi-1)$ as in
\cref{sub:slicings}, we may assume that
\[
                     \phi=1,\qquad Z(v)=-1.
\]
This normalization preserves the slice under consideration and
the ratios $Z(w)/Z(v)$, hence also $\ell_\sigma(v)$. It divides all
masses by $c$, so \eqref{eq:stable-mass-hom} still holds with $cC_S$
in place of $C_S$.

Let $C$ be a smooth projective connected curve and $\cF$ a family
of objects of class $v$ in $\cP(1)$ inducing $h\colon C\to M_\sigma(v)$.
Write $p,q$ for the projections from $C\times\scX$ to $C,\scX$,
respectively. For a line bundle $N$ on $C$ set
\[
  \Phi(-)=\rmR q_*(\cF\otimes p^*(-)),\qquad
  Q(N)=\Phi(N),\qquad d=\deg h^*\ell_\sigma(v).
\]
For a closed point $t\in C$, the quotient $N(t)/N$ is a skyscraper
sheaf at $t$. Thus
$[Q(N(t))]=[Q(N)]+v$ in $L$. Writing $N$ as the line bundle of
a divisor and applying \eqref{eq:general-degree}, we obtain
\begin{equation}\label{eq:transform-charge}
   Z(Q(N))=Z(Q(\cO_C))-\deg N,\qquad
   \Im Z(Q(N))=d.
\end{equation}
Choose an integer $e$ nearest to $\Re Z(Q(\cO_C))$ and write
$\Pic^e(C)$ for the Picard variety of line bundles of degree $e$.
Then $|\Re Z(Q(N))|\le 1/2$ for every $N\in\Pic^e(C)$.

\emph{Restriction to a general fibre.}
Let $U,V$ be perfect complexes of weight one on $C\times\scX$ with
$\Hom(U_t,V_t[i])=0$ for every closed point $t\in C$ and $i<0$.
Then a nonzero morphism $U\to V$ remains nonzero on a general fibre.
Indeed, $U^\vee\otimes V$ descends to $C\times X$, so
$K=\rmR p_*(U^\vee\otimes V)$ is perfect and commutes with base
change \cite[Tag~0B91(1)]{stacks-project}. By our assumption and
\cite[Tag~0BCD]{stacks-project}, we may represent $K$ locally by a
complex of vector bundles in degrees $\ge0$. Thus
$\Hom(U,V)=\rmH^0(C,\bH^0(K))$. Locally a morphism is a section of
the degree-zero term killed by the differential. A nonzero section
remains nonzero on a dense open set, and there are no boundaries in
degree zero on any fibre.

Let $\omega_C$ be the canonical bundle of $C$. We will also use
the right adjoint to $\rmR q_*$ on perfect complexes,
\[
          q^!B=q^*B\otimes p^*\omega_C[1].
\]
Indeed, for a perfect complex $R$ the trace
$\operatorname{tr}_C\colon\rmH^1(C,\omega_C)\to\bC$ induces a pairing
\[
  \rmR q_*R\otimes\rmR q_*(R^\vee\otimes p^*\omega_C)[1]
       \longrightarrow \cO_\scX .
\]
On \'etale charts of $\scX$ both factors are perfect and commute
with base change, so the pairing is perfect by Serre duality on the
fibres \cite[Tags~0B91(1), 0BCD, 0FVV(7) and~0FVY]{stacks-project}.
The adjunction now follows from the projection formula. Here and below
we use \cite[Lemma~2.5(3) and Corollaries~4.12--4.13]{HallRydh2017}
for the projection formula and flat base change, as $q$ is
representable, proper and flat.

\emph{Phases of the transform.}
We claim that all HN phases of $Q(N)$ lie in $[0,1]$. Suppose
$Q(N)\ne0$, and let $A$ and $B$ be its first and last HN factors.
The canonical maps $A\to Q(N)$ and $Q(N)\to B$ are nonzero.
Indeed, in the triangle $A\to Q(N)\to U\to A[1]$, phase
orthogonality gives $\Hom(A,U[-1])=0$, so $\id_A$ has nonzero
image in $\Hom(A,Q(N))$. The argument for $B$ is dual.

Put $R=\cF\otimes p^*N$. By adjunction we have nonzero maps
\[
                 q^*A\longrightarrow R,\qquad
                 R\longrightarrow q^!B.
\]
If $\phi(A)>1$, then $\Hom(A,\cF_t[i])=0$ for $i\le0$ since
$\cF_t$ has phase one. Similarly, if $\phi(B)<0$, then
$\Hom(\cF_t,B[1+i])=0$ for $i\le0$. Either vanishing contradicts
the restriction argument above. Thus the imaginary part of the
central charge of every HN factor is nonnegative. By
\eqref{eq:transform-charge},
\begin{equation}\label{eq:transform-nef}
                    d\ge0 .
\end{equation}
This holds for every family as above, including those with no
stable fibres.

Suppose now that $h$ is nonconstant and the general fibre of $\cF$
is stable. For every line bundle $N$ we then have
\begin{equation}\label{eq:transform-heart}
   Q(N)\in\cP((0,1]),\qquad
   \Hom(S,Q(N))=0\quad\text{for every }S\in\cP(1).
\end{equation}
Indeed, if $\phi(B)=0$, then $B[1]$ and $\cF_t$ both lie in
$\cP(1)$, so $\Hom(\cF_t,B[1+i])=0$ for $i<0$. Restricting
$R\to q^!B$ to a general fibre and trivializing $N$ and $\omega_C$
at $t$ gives a nonzero map $\cF_t\to B[1]$. Since $\cF_t$ is
simple in $\cP(1)$, it must occur among the finitely many
Jordan--H\"older factors of $B[1]$. This would force $h$ to be
constant by \cref{lm:closed-and-lifts}. Similarly, a nonzero map
$S\to Q(N)$ with $S\in\cP(1)$ would give, by adjunction and
restriction, a simple quotient $S\twoheadrightarrow\cF_t$ for
general $t$, again a contradiction.

\subsection{Variation in the Picard variety}\label{sub:mass-picard}

The difficulty in bounding $m_\sigma(Q(N))$ by $|Z(Q(N))|$ is
that the central charges of the first and last HN factors may
nearly cancel. We shall see that if $h$ is nonconstant and the
general fibre of $\cF$ is stable, then for very general
$N\in\Pic^e(C)$ either the first phase is bounded away from $1$ or
the last is bounded away from $0$. We begin with the following vanishing.

\begin{lm}[Variation of the first map]\label{lm:picard-composite}
For very general $N\in\Pic^e(C)$, let
$A\xrightarrow{a}Q(N)\xrightarrow{b}B$ be morphisms in $\cD$ with
$\Hom(A,B)=0$. Then the composite of their adjoints
\begin{equation}\label{eq:adjoint-composite}
  q^*A\xrightarrow{\widetilde a}\cF\otimes p^*N
      \xrightarrow{\widetilde b} q^*(B[1])\otimes p^*\omega_C
\end{equation}
is zero.
\end{lm}

\begin{proof}
Fix $t_0\in C$ and take the Poincar\'e bundle on $C\times\Pic^e(C)$,
i.e., the universal line bundle trivialized along
$\{t_0\}\times\Pic^e(C)$ \cite[Tags~0B9Z and~0BA0(1)--(2)]{stacks-project}.
Choose a locally free sheaf $\cU$ of weight one and positive rank
as in \cref{sub:preBr}. Via Morita equivalence, represent $\cF$ by
a bounded complex of coherent left modules over the pullback of
$\mathcal A_\cU$.
By finite presentation \cite[Tags~01ZM and~01ZR]{stacks-project}
we may choose a countable algebraically closed subfield $k\subset\bC$
over which $X$, $\mathcal A_\cU$, $C$, this complex, $\Pic^e(C)$
and the rigidified Poincar\'e bundle are defined.

Let $P$ be the resulting $k$-model of $\Pic^e(C)$. Avoiding the
base changes of the countably many proper closed $k$-subvarieties
of $P$, we may assume that $N$ lies over its generic point. Thus
$N$ determines an embedding $k(P)\hookrightarrow\bC$. Note that
this choice of $N$ is independent of $A,B,a,b$.

\emph{Lifting the first map.}
Set $D=\bC[\epsilon]/(\epsilon^2)$ and denote by $j_0\colon\bC\to D$
the usual inclusion. Write $\Phi_D$ for the transform with kernel
the pullback of $\cF$ along $j_0$. Let
$\eta\in T_N\Pic^e(C)=\rmH^1(C,\cO_C)$. The corresponding
deformation $N_\eta$ on $C_D$ gives a self-extension of $N$ with
class $\eta_N\colon N\to N[1]$. Indeed, a cocycle $(\eta_{ij})$
representing $\eta$ multiplies the transition functions of $N$ by
$1+\epsilon\eta_{ij}$ \cite[Tag~0C6R]{stacks-project}.

Since $N$ lies over the generic point of $P$, $\eta$ induces a
$k$-algebra map $k(P)\to D$ lifting the chosen embedding.
By formal smoothness of $\bC/k(P)$ in characteristic zero
\cite[Tag~0321(1)]{stacks-project}, this map extends to a
$k$-algebra homomorphism $j_\eta\colon\bC\to D$ reducing to the
identity. For the data defined over $k$, base change along $j_\eta$
agrees with base change along $j_0$. On the
other hand, the pullback of $N$ along $j_\eta$ is $N_\eta$ by
the defining property of the Poincar\'e bundle. Writing $A_\eta$
for the pullback of $A$ along $j_\eta$, we thus obtain a lift of $a$
\[
        A_\eta\longrightarrow \Phi_D(N_\eta).
\]
Thus the source may deform while the kernel of $\Phi_D$ stays fixed.

Tensor this lift over $D$ in the derived sense with
$0\to(\epsilon)\to D\to\bC\to0$ and restrict scalars along $j_0$.
We obtain a morphism of exact triangles whose first and third
vertical maps both identify with $a$. The target triangle is the
image under $\Phi$ of the self-extension of $N$ above. Indeed, for
the finite projections $\pi_C\colon C_D\to C$ and
$\pi_{\scX}\colon\scX_D\to\scX$ defined by $j_0$,
the projection formula and flat base change give
\[
  \pi_{\scX*}\Phi_D(N_\eta)\simeq\Phi(\pi_{C*}N_\eta)
\]
compatibly with the filtrations by $\epsilon$. Writing
$\partial_A\colon A\to A[1]$ for the boundary map of the source
triangle, we obtain
\[
   \Phi(\eta_N)a=a[1]\partial_A.
\]
Only $a$ has been lifted, so this argument requires no relative
HN filtration.

\emph{Pairing with the tangent vector.}
Choose a basis $(s_i)$ of $\rmH^0(C,\omega_C)$.
After descending $A^\vee\otimes B$ to $X$, the K\"unneth formula
\cite[Tag~0FLQ]{stacks-project} identifies the composite in
\eqref{eq:adjoint-composite} with an element
\[
   \widetilde b\widetilde a
      =\sum_i u_i\otimes s_i\in\Ext^1(A,B)\otimes\rmH^0(C,\omega_C).
\]
The other summand $\Hom(A,B)\otimes\rmH^1(C,\omega_C)$ vanishes
by assumption. Pairing with $\eta$ gives, up to the sign convention
for the boundary map,
\[
  b[1]\Phi(\eta_N)a=\sum_i u_i\,\operatorname{tr}_C(s_i\smile\eta).
\]
Indeed, write $a$ using the unit of $q^*\dashv\rmR q_*$ and $b$
using the counit of $\rmR q_*\dashv q^!$. By naturality, tensoring
with $p^*\eta$ can be performed after applying $\widetilde b$.
The projection formula then gives cup product on $C$ followed by
the trace $\rmH^1(C,\omega_C)\to\bC$ of \cref{sub:mass-curve}.

But the identity obtained by lifting $a$ gives
\[
   b[1]\Phi(\eta_N)a=(ba)[1]\partial_A=0
\]
for every $\eta$, since $\Hom(A,B)=0$. Taking $\eta$ successively
in the dual basis of $\rmH^1(C,\cO_C)$ under Serre duality
\cite[Tag~0FW4]{stacks-project}, we obtain $u_i=0$ for all $i$,
as desired.
\end{proof}

\begin{lm}[Mass of the transform]\label{lm:mass-transform}
Suppose that $h$ is nonconstant and the general fibre of $\cF$ is
stable. There is a constant $0<\varepsilon<1/4$, depending only on
the normalized stability condition, such that for very general
$N\in\Pic^e(C)$, with $e$ as in \cref{sub:mass-curve}, we have
\begin{equation}\label{eq:mass-transform}
  m_\sigma(Q(N))\le
  \frac{|Z(Q(N))|}{\sin(\pi\varepsilon/2)}
  \le\frac{d+1/2}{\sin(\pi\varepsilon/2)} .
\end{equation}
\end{lm}

\begin{figure}[htbp]
\centering
\definecolor{sector}{HTML}{26496C}
\definecolor{charge}{HTML}{006D68}
\definecolor{bound}{HTML}{98470D}
\begin{tikzpicture}[>=stealth,font=\small,line cap=round,
    axis/.style={->,black!60,thin},ray/.style={sector,semithick},
    vector/.style={->,charge,line width=1.1pt}]
  \begin{scope}[yshift=-1.16cm]
    \fill[sector!7] (0,0) -- (2.58,0) arc (0:140:2.58) -- cycle;
    \draw[axis] (-2.93,0) -- (3.04,0) node[right] {$\Re$};
    \draw[ray] (140:2.58) -- (0,0) -- (2.58,0);
    \draw[ray,densely dashed] (0,0) -- (70:2.93)
      node[above] {bisector};
    \draw[sector] (.79,0) arc (0:70:.79);
    \node[sector] at (56:1.08) {$\theta$};
    \draw[bound] (140:1.09) arc (140:180:1.09);
    \node[bound] at (160:1.63) {$\pi\varepsilon$};
    \draw[vector] (0,0) -- (32:2.29) node[right] {$Z(Q_k)$};
    \fill (0,0) circle (1.2pt) node[below] {$0$};
  \end{scope}

  \node at (5.24,0) {$\displaystyle z_k=e^{-i\theta}\frac{Z(Q_k)}{|Z(Q_k)|}$};

  \begin{scope}[xshift=9.02cm,scale=2.03]
    \coordinate (U) at (70:1);
    \coordinate (L) at (-70:1);
    \coordinate (Z) at (-38:1);
    \coordinate (O) at (0,0);
    \fill[sector!7] (U) arc (70:-70:1) -- cycle;
    \draw[axis] (-.19,0) -- (1.36,0) node[right] {$\Re$};
    \draw[axis] (0,-1.03) -- (0,1.12) node[above] {$\Im$};
    \draw[ray,thin] (U) -- (O) -- (L);
    \draw[sector,line width=1.1pt] (U) arc (70:-70:1);
    \draw[bound,densely dashed,semithick] (U) -- (L);
    \fill[bound] (U) circle (.03) (L) circle (.03);
    \draw[bound] (70:.62) arc (70:90:.62);
    \draw[bound,thin] (80:.62) -- (-.23,.77)
      node[left] {$\pi\varepsilon/2$};
    \draw[charge,densely dotted,semithick] (Z) -- (Z|-O);
    \draw[charge,thin] (Z|-O) ++(-.075,0) -- ++(0,-.075) -- ++(.075,0);
    \draw[vector] (O) -- (Z) node[below right] {$z_k$};
    \fill[charge] (Z|-O) circle (.025) node[above,xshift=-2pt] {$\Re z_k$};
    \fill[bound] (U|-O) circle (.025) node[above left,inner sep=2pt] {$s$};
    \fill (O) circle (.02) node[below left] {$0$};
  \end{scope}
\end{tikzpicture}
\caption{The sector for $[0,1-\varepsilon]$ in \cref{lm:mass-transform}.
Both this interval and $[\varepsilon,1]$ yield the same unit arc after
rotation and rescaling. Its endpoints realize the lower bound
$\Re z_k\ge s=\sin(\pi\varepsilon/2)$.}
\label{fig:mass-projection}
\end{figure}
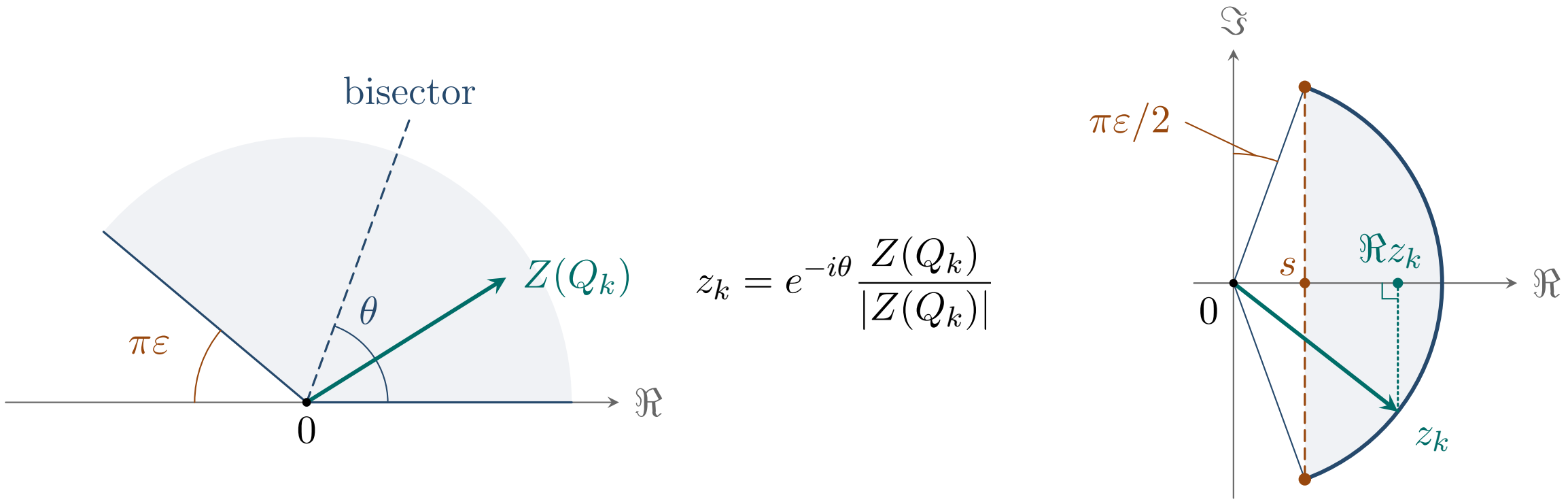

\begin{proof}
Apply \cref{lemma:uniform-factors}\ref{item:phase-gap} with
$M=2$ and $\phi=1$. Taking $\varepsilon$ smaller than both the
resulting $\delta$ and $1/4$, we see that every nonzero object
of mass at most two with all its HN phases in
$[1-\varepsilon,1+\varepsilon]$ belongs to $\cP(1)$. In particular,
$\varepsilon$ is independent of $C$, $\cF$ and $N$.

Choose $N$ as in \cref{lm:picard-composite} and put $Q=Q(N)$.
We may assume $Q\ne0$. By \eqref{eq:transform-heart},
$Q\in\cP((0,1])$. Suppose that its first and last HN factors
$A$ and $B$ satisfy
\[
            \phi(A)>1-\varepsilon,\qquad \phi(B)<\varepsilon.
\]
The inclusion $a\colon A\to Q$ and the projection $b\colon Q\to B$
are nonzero, and $\Hom(A,B)=0$. Hence the composite of their
adjoints vanishes by \cref{lm:picard-composite}.

Both adjoints remain nonzero on a general fibre by the restriction
argument of \cref{sub:mass-curve}. Indeed, for $i<0$ we have
$\Hom(A,\cF_t[i])=0$ since $\phi(A)>0$, and
$\Hom(\cF_t,B[1+i])=0$ since $\phi(B)<1$.
Thus, suppressing one-dimensional tensor factors, we have two
nonzero maps with zero composite
\[
                    A\longrightarrow\cF_t\longrightarrow B[1].
\]
Now $1-\varepsilon<\phi(A)\le1$ and
$1<\phi(B[1])<1+\varepsilon$. Thus all three objects lie in
the heart $\mathcal B=\cP((1/2,3/2])$. Let $I$ and $J$ be the
respective images in this heart, so that
\[
   A\twoheadrightarrow I\hookrightarrow\cF_t,\qquad
   \cF_t\twoheadrightarrow J\hookrightarrow B[1].
\]
The HN filtrations of $I$ and $J$ are filtrations in $\mathcal B$.
In particular the last HN factor of $I$ is a quotient of $A$
and its first is a subobject of $\cF_t$, and similarly for $J$.
Phase orthogonality therefore gives
\[
  \begin{aligned}
    1-\varepsilon<\phi(A)
      &\le\phi^-(I)\le\phi^+(I)\le\phi(\cF_t)=1,\\
    1=\phi(\cF_t)
      &\le\phi^-(J)\le\phi^+(J)\le\phi(B[1])<1+\varepsilon.
  \end{aligned}
\]
Since $-\Re Z$ is additive and nonnegative on $\mathcal B$, for
$E=I,J$ we have $-\Re Z(E)\le-\Re Z(\cF_t)=1$. On the other hand,
each HN factor $E_k$ of $E$ has phase $\phi_k$ with
$|\phi_k-1|\le\varepsilon$. Hence
\[
  1\ge -\Re Z(E)=\sum_k |Z(E_k)|\cos\bigl(\pi(\phi_k-1)\bigr)
  \ge\cos(\pi\varepsilon)m_\sigma(E).
\]
It follows that $m_\sigma(E)\le1/\cos(\pi\varepsilon)<2$.
By our choice of $\varepsilon$, both $I$ and $J$ lie in $\cP(1)$.
But $\cF_t$ is simple in this slice, so $I\hookrightarrow\cF_t$
and $\cF_t\twoheadrightarrow J$ are isomorphisms. Thus
$A\to\cF_t$ is an epimorphism in $\mathcal B$ and
$\cF_t\to B[1]$ a monomorphism, contradicting the vanishing
of their composite.

Consequently the HN phases of $Q$ all lie in $[0,1-\varepsilon]$
or all lie in $[\varepsilon,1]$. Let $\theta$ be the argument of
the bisector of the corresponding sector. For each HN factor $Q_k$
of phase $\phi_k$ we have $|\pi\phi_k-\theta|\le\pi(1-\varepsilon)/2$.
After rotation by $-\theta$, the unit vectors in these directions
lie on the arc in \cref{fig:mass-projection}.
Projecting onto the bisector gives
\[
  \begin{aligned}
    |Z(Q)|&\ge\Re\bigl(e^{-i\theta}Z(Q)\bigr)
      =\sum_k |Z(Q_k)|\cos(\pi\phi_k-\theta)\\
      &\ge\sin(\pi\varepsilon/2)\,m_\sigma(Q).
  \end{aligned}
\]
The second inequality in \eqref{eq:mass-transform} follows from
\eqref{eq:transform-charge}, \eqref{eq:transform-nef} and
$|\Re Z(Q)|\le1/2$.
\end{proof}

\subsection{Multiplicity at a stable point and ampleness}

\begin{proof}[Proof of \cref{thm:mass-ampleness}]
Fix $0\ne v\in L$ and $\phi\in\bR$. We may assume that
$\cM_\sigma(v,\phi)$ is nonempty. Normalize as in
\cref{sub:mass-curve} and denote the resulting stability condition
by $\sigma_0=(Z_0,\cP_0)$. Thus $\cP_0(1)=\cP(\phi)$ and $Z_0(v)=-1$.

\emph{Induction on the mass.}
For each class $u=[E]$ with $0\ne E\in\cP_0(1)$ put
\[
  c_u=-Z_0(u),\qquad M(u)=M_{\sigma_0}(u,1),\qquad
  \ell(u)=\ell_{\sigma_0}(u).
\]
Thus $c_u=m_{\sigma_0}(E)>0$. By the support property
(\cref{sub:deformations}), $\|u\|\le Kc_u$ for a fixed norm on
$L_\bR$ and a constant $K$ independent of $u$. Since $L$ is a
lattice, only finitely many such classes satisfy $c_u\le c_v=1$.
For these classes we prove by induction on $c_u$ that $M(u)$ is
projective and $\ell(u)$ ample.

Let $\iota\colon Y\hookrightarrow M(u)$ be an integral closed subspace
of dimension $n>0$. As $M(u)$ is proper, the Nakai--Moishezon
criterion for real line bundles on algebraic spaces
\cite[Theorem~1.6]{FujinoMiyamoto2023}, applied to a representative
of $\ell(u)$ in $\Pic(M(u))\otimes_\bZ\bR$, reduces us to showing that
\[
                      \ell(u)^n\cdot Y>0.
\]

\emph{Subspaces in the strictly semistable locus.}
Suppose first that $Y$ does not meet the stable locus. By
\cref{lm:finite-sums} and irreducibility, it lies in the image of
a finite morphism $s=s_{a,b}\colon M(a)\times M(b)\to M(u)$
with $u=a+b$. As $c_u=c_a+c_b$ and $c_a,c_b>0$, both summands
have smaller mass. In particular this case cannot occur for the
least mass, and by induction $\ell(a)$ and $\ell(b)$ are ample
on the projective schemes $M(a)$ and $M(b)$.

Writing $\operatorname{pr}_1,\operatorname{pr}_2$ for the two
projections from $M(a)\times M(b)$, we claim that
\begin{equation}\label{eq:sum-polarization}
  s^*\ell(u)=\frac{c_a}{c_u}\operatorname{pr}_1^*\ell(a)
            +\frac{c_b}{c_u}\operatorname{pr}_2^*\ell(b).
\end{equation}
Indeed, let $g=(g_1,g_2)\colon C\to M(a)\times M(b)$ be a morphism
from a smooth projective connected curve. Apply
\cref{lm:closed-and-lifts} first to $g_1$ and then to the pullback
of $g_2$ to the resulting cover. Pulling the first family back to
the second cover, we obtain a finite surjection $\nu\colon C'\to C$
and families $\cE_1,\cE_2$ inducing $g_1\circ\nu,g_2\circ\nu$,
respectively. Their direct sum induces $s\circ g\circ\nu$.

Set $W_i=[\rmR q_*\cE_i]$ for the projection
$q\colon C'\times\scX\to\scX$. Since
$d_{\sigma_0}(w)=\Im Z_0/c_w$ for $w=a,b,u$, \eqref{eq:general-degree}
gives
\[
  \begin{aligned}
    c_u\deg(s\circ g\circ\nu)^*\ell(u)
      &=\Im Z_0(W_1+W_2)\\
      &=c_a\deg(g_1\circ\nu)^*\ell(a)
        +c_b\deg(g_2\circ\nu)^*\ell(b).
  \end{aligned}
\]
Dividing by $c_u\deg\nu$ proves \eqref{eq:sum-polarization}.

It follows that $s^*\ell(u)$ is ample. Indeed, choose very ample
classes $H_1,H_2$ on the two factors. By openness of the ample cone,
for $\lambda>0$ sufficiently small both
$(c_a/c_u)\ell(a)-\lambda H_1$ and $(c_b/c_u)\ell(b)-\lambda H_2$
are ample. Thus $s^*\ell(u)$ is the sum of their nef pullbacks and
$\lambda$ times the hyperplane class $\operatorname{pr}_1^*H_1+
\operatorname{pr}_2^*H_2$ of the Segre embedding.

Since $s^{-1}(Y)\to Y$ is finite and surjective, some irreducible
component $Y'$ with its reduced structure maps onto $Y$. Thus
$\dim Y'=n$ and the projection formula \cite[Tag~0EDJ]{stacks-project},
extended by multilinearity to real classes, gives
\[
  \deg(Y'/Y)\,\ell(u)^n\cdot Y=(s^*\ell(u))^n\cdot Y'>0.
\]

\emph{Subspaces meeting the stable locus.}
Suppose now that $Y\cap M(u)^{\st}\ne\varnothing$. This case
includes the first step of the induction. To apply
\cref{sub:mass-curve,sub:mass-picard} to $u$, put
$\sigma_u=(Z_u,\cP_0)$ with $Z_u=Z_0/c_u$.
Then $Z_u(u)=-1$, and neither $M(u)$
nor $\ell(u)$ changes. Since $m_{\sigma_u}=m_{\sigma_0}/c_u$,
the bound \eqref{eq:stable-mass-hom} persists upon multiplying the
constant for $\sigma_0$ by $c_u$. In what follows $C_S$ and
$\varepsilon$ are the constants in \eqref{eq:stable-mass-hom}
and \eqref{eq:mass-transform} for $\sigma_u$.

Write $\pi_u\colon\mathfrak M(u)\to M(u)$ for the good moduli
space morphism.
Its diagonal is separated, being a base change of the quasi-affine
diagonal of $\mathfrak M(u)$. At any geometric point $E$ over $K$,
put $A=\operatorname{End}(E)$. For every $K$-algebra $R$, flat base
change gives $\operatorname{End}(E_R)\simeq A\otimes_K R$. Thus the
stabilizer of $E$ is the affine group $A^\times$, the principal open
in the finite-dimensional vector space $A$ where the determinant of
left multiplication is nonzero. Consequently
\cite[Theorem~1.1 and Remark~1.2(ii)]{BejleriElmantoSatriano2025}
gives an alteration $f_0\colon T_0\to Y$ by a quasi-projective
scheme and a lift of $\iota\circ f_0$ to $\mathfrak M(u)$.
Since $Y$ is proper and $f_0$ is proper, $T_0$ is projective.
Indeed, any immersion $T_0\hookrightarrow\bP^N$ is proper, hence
closed \cite[Tag~0BCL]{stacks-project}.

As $\Spec\bC$ is excellent of dimension zero, the theorem of Temkin
invoked in \cite[Remark~1.2(iii)]{BejleriElmantoSatriano2025}
gives a further projective alteration of $T_0$ with regular source.
This source is smooth over $\bC$ and its irreducible components
are disjoint. Choosing one dominating $Y$, we obtain a smooth
integral projective variety $T$ and a commutative diagram
\[
\begin{tikzcd}[column sep=large]
  T \arrow[r,"\widetilde f"] \arrow[d,"f"'] &
    \mathfrak M(u) \arrow[d,"\pi_u"]\\
  Y \arrow[r,hook,"\iota"'] & M(u)
\end{tikzcd}
\]
where $f$ is proper, surjective and generically finite.

Let $\cE$ be the family on $T\times\scX$ classified by
$\widetilde f$ and set $D=f^*\iota^*\ell(u)$. For an integral
curve $\Gamma\subset T$ with normalization
$\nu_\Gamma\colon\widetilde\Gamma\to\Gamma\subset T$, we have
\[
  D\cdot\Gamma=\deg\nu_\Gamma^*D
  =\deg(\iota\circ f\circ\nu_\Gamma)^*\ell(u)\ge0.
\]
Indeed, the normalization has degree one
\cite[Tag~0AYZ]{stacks-project}, and \eqref{eq:transform-nef}
applies to the pullback of $\cE$ even if all its fibres are strictly
semistable. Thus $D$ is nef.

\emph{Multiplicity at a stable point.}
We seek a point $x\in T$ where the \emph{Seshadri constant} of $D$,
the infimum of $(D\cdot\Gamma)/\operatorname{mult}_x\Gamma$ over
integral curves $\Gamma$ through $x$, is positive
(cf.\ \cite[Definition~5.1.1 and Propositions~5.1.5 and~5.1.9]{Lazarsfeld2004I}).
Since $f$ is proper and generically finite, it is finite over a
dense open subset of $Y$ \cite[Tag~0AD5]{stacks-project}. This
open set meets the nonempty open subset
$\iota^{-1}(M(u)^{\st})$ by \cref{lm:finite-sums}. Choose a
complex point $x\in T$ over their intersection. Then $S=\cE_x$
is stable and $f^{-1}(f(x))$ is finite.

For any nonconstant morphism $g\colon C\to T$
from a smooth projective connected curve whose image contains $x$,
let $B=g^{-1}(x)$ be the scheme-theoretic inverse image. Thus for
the ideal sheaf $\mathfrak m_x$ of $x$ we have
$\mathfrak m_x\cO_C=\cO_C(-B)$. We claim that
\begin{equation}\label{eq:point-multiplicity}
   \deg g^*D\ge \delta_x\deg B,\qquad
   \delta_x=\frac{\sin(\pi\varepsilon/2)}{C_S}>0 .
\end{equation}

The family $\cF=\mathbf L(g\times\id_{\scX})^*\cE$ induces
$h=\iota\circ f\circ g\colon C\to M(u)$. This map is nonconstant,
since otherwise $g(C)$ would lie in the finite fibre $f^{-1}(f(x))$.
Moreover, the general fibre of $\cF$ is stable by openness of the
stable locus. We may therefore apply \eqref{eq:transform-heart}
and \cref{lm:mass-transform} with $d=\deg h^*\ell(u)=\deg g^*D$.

The point of taking the scheme-theoretic inverse image is that
$\cF$ restricts to the constant family with fibre $S$ on the whole
of $B$, including its nonreduced structure. Indeed, writing
$j\colon B\hookrightarrow C$, the composite $g\circ j$ factors
through $x$ since $\mathfrak m_x\cO_B=0$. Let
$k=j\times\id_{\scX}$ and write $r_B,q_B$ for the projections
of $B\times\scX$ to $B,\scX$, respectively. By functoriality of
derived pullback \cite[Tag~0D5S]{stacks-project} we have
\[
    \mathbf L k^*\cF
      \simeq\mathbf L((g\circ j)\times\id_{\scX})^*\cE
      \simeq q_B^*S,
\]
where $q_B$ is flat since $B$ is flat over $\bC$.

In the notation of \cref{sub:mass-curve}, take a line bundle $N$
on $C$ and put $L_B=N(B)|_B$ and $V=\rmH^0(B,L_B)$.
Flat base change gives $p^*j_*L_B\simeq k_*r_B^*L_B$. Since
$q\circ k=q_B$, the projection formula gives
\[
  \begin{aligned}
    \Phi(j_*L_B)
      &\simeq\rmR q_*(\cF\otimes k_*r_B^*L_B)\\
      &\simeq\rmR q_{B*}(\mathbf L k^*\cF\otimes r_B^*L_B)\\
      &\simeq S\otimes\rmR q_{B*}r_B^*L_B
       \simeq S\otimes_\bC V.
  \end{aligned}
\]
For the last isomorphism we used flat base change from $\Spec\bC$
and the fact that $\rmR\Gamma(B,L_B)=V$ since $B$ is finite.

Applying $\Phi$ to $0\to N\to N(B)\to j_*L_B\to0$ now gives the
exact triangle
\[
  Q(N)\longrightarrow Q(N(B))\longrightarrow
  S\otimes_\bC V\xrightarrow{\partial} Q(N)[1].
\]
Since $\Hom(S,Q(N(B)))=0$ by \eqref{eq:transform-heart} and
$\operatorname{End}(S)=\bC$ by stability, applying $\Hom(S,-)$
gives an injection
\[
  V\hookrightarrow\Hom(S,Q(N)[1]),\qquad
  \xi\longmapsto\partial\circ(\id_S\otimes\xi).
\]
As $L_B$ is invertible on $B$, $\dim_\bC V=\operatorname{length}(B)=\deg B$.
Choose $N$ as in \cref{lm:mass-transform}. By
\eqref{eq:stable-mass-hom} and shift invariance of the mass we get
\[
  \begin{aligned}
    \deg B &\le \dim_\bC\Hom(S,Q(N)[1])
            \le C_S\,m_{\sigma_u}(Q(N))\\
           &\le \frac{C_S}{\sin(\pi\varepsilon/2)}
                 \bigl(d+\tfrac12\bigr)
            = \delta_x^{-1}\bigl(\deg g^*D+\tfrac12\bigr).
  \end{aligned}
\]

To remove the constant term, take a finite cover $\nu\colon C'\to C$
of degree $k$ by a smooth projective connected curve. Such covers
exist for arbitrarily large $k$. Indeed, take a rational function
$r$ with a simple zero. Then $z^k-r$ is Eisenstein at that point,
and we take the smooth projective model of the resulting extension
of $\bC(C)$ \cite[Tags~0BY1 and~0CCL]{stacks-project}.

Apply the preceding argument to $g\circ\nu$, choosing a very general
line bundle of the prescribed degree on $C'$. The stable object
$S=\cE_x$ and the stability condition $\sigma_u$ are unchanged.
Thus we may use the same $C_S$ in \eqref{eq:stable-mass-hom}
and the same $\varepsilon$ in \cref{lm:mass-transform}.
The inverse image of $x$ is now $\nu^*B$, so both degrees are
multiplied by $k$ \cite[Tag~0AYZ]{stacks-project}. Dividing by
$k$ gives
\[
            \delta_x\deg B\le\deg g^*D+\frac{1}{2k}.
\]
Letting $k$ tend to infinity proves \eqref{eq:point-multiplicity}.

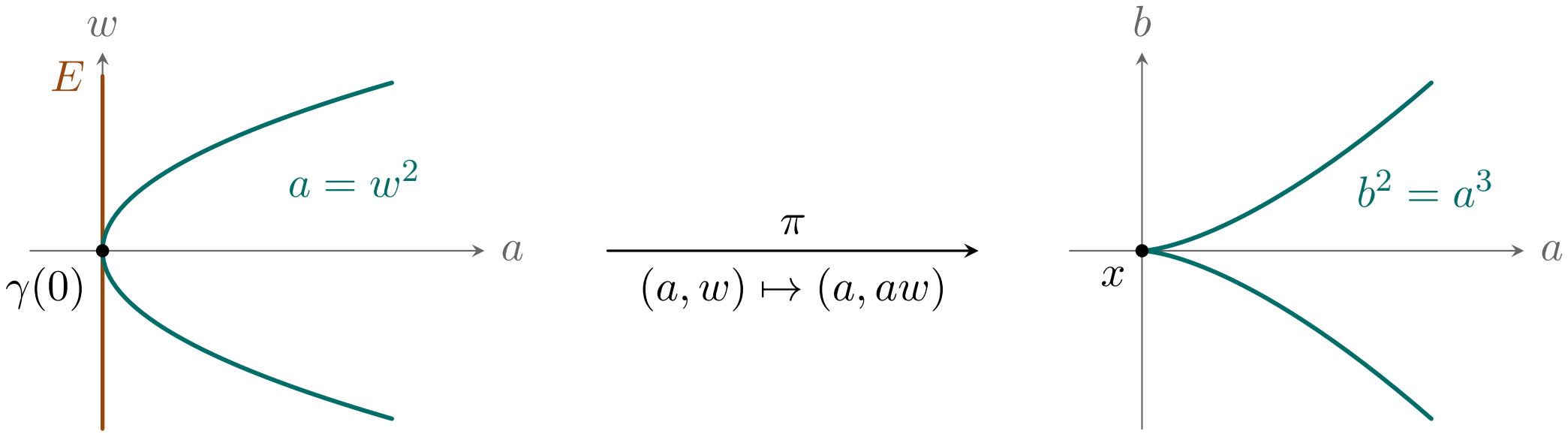
\begin{figure}[htbp]
\centering
\definecolor{branch}{HTML}{006D68}
\definecolor{exceptional}{HTML}{98470D}
\begin{tikzpicture}[>=stealth,font=\small,line cap=round,
    axis/.style={->,black!60,thin},
    curve/.style={branch,line width=1.1pt}]
  \begin{scope}[x=2.55cm,y=1.48cm]
    \draw[axis] (-.25,0) -- (1.32,0) node[right] {$a$};
    \draw[axis] (0,-1.06) -- (0,1.18) node[above] {$w$};
    \draw[exceptional,line width=1pt] (0,-1.06) -- (0,1.04)
      node[left] {$E$};
    \draw[curve] plot[domain=-1:1,samples=65,variable=\t] ({\t*\t},\t);
    \node[branch] at (.87,.43) {$a=w^2$};
    \fill (0,0) circle (1.65pt) node[below left] {$\gamma(0)$};
  \end{scope}

  \draw[->,semithick] (4.45,0) -- (7.72,0)
    node[midway,above] {$\pi$}
    node[midway,below] {$(a,w)\mapsto(a,aw)$};

  \begin{scope}[xshift=9.16cm,x=2.55cm,y=1.48cm]
    \draw[axis] (-.25,0) -- (1.32,0) node[right] {$a$};
    \draw[axis] (0,-1.06) -- (0,1.18) node[above] {$b$};
    \draw[curve] plot[domain=-1:1,samples=65,variable=\t] ({\t*\t},{\t*\t*\t});
    \node[branch] at (.98,.37) {$b^2=a^3$};
    \fill (0,0) circle (1.65pt) node[below left] {$x$};
  \end{scope}
\end{tikzpicture}
\caption{The cusp $g(t)=(t^2,t^3)$ on a smooth surface lifts to
$\gamma(t)=(t^2,t)$, tangent to $E$. Locally
$\mathfrak m_x\cO_C=(t^2,t^3)=(t^2)$, so the single point over $x$
has multiplicity two in $B=\gamma^*E=2[0]$.}
\label{fig:exceptional-contact}
\end{figure}

\emph{Positivity of the top self-intersection.}
If $n=1$, take $g=\id_T$ in \eqref{eq:point-multiplicity} to obtain
$\deg D\ge\delta_x$. If $n\ge2$, let $\pi\colon\widehat T\to T$
be the blowup of $x$ with exceptional divisor $E$. Recall that
\[
   \mathfrak m_x\cO_{\widehat T}=\cO_{\widehat T}(-E),\qquad
   E\simeq\bP^{n-1},\qquad \cO_E(-E)\simeq\cO_{\bP^{n-1}}(1)
\]
by \cite[Tags~02OS(2)--(3) and~0FUT]{stacks-project}.
We claim that $\pi^*D-\delta_x E$ is nef. For an integral curve
in $\widehat T$ meeting $E$ but not contained in it, let
$\gamma\colon C\to\widehat T$ be its normalization map.
Then $g=\pi\circ\gamma$ satisfies $g^{-1}(x)=\gamma^*E$, so the
claim follows from \eqref{eq:point-multiplicity}.
\Cref{fig:exceptional-contact} illustrates how tangency to $E$
contributes to $\deg B$.
For curves
disjoint from $E$ it follows from nefness of $D$, and for curves
in $E$ from ampleness of $\cO_E(-E)$.

The restriction of $\pi^*D$ to $E$ is numerically trivial, and
$E^n=(-1)^{n-1}$. Applying Kleiman's theorem
\cite[Theorem~1.4.9]{Lazarsfeld2004I} to $\pi^*D-\delta_x E$ gives
\[
             0\le(\pi^*D-\delta_x E)^n=D^n-\delta_x^n .
\]
Thus in either case the projection formula gives
\[
         \deg(f)\,\ell(u)^n\cdot Y=D^n\ge\delta_x^n>0.
\]
The Nakai--Moishezon criterion now gives ampleness of $\ell(u)$
and projectivity of $M(u)$ \cite[Theorem~1.6 and its proof]{FujinoMiyamoto2023}.
This completes the induction. Taking $u=v$ proves the theorem.
\end{proof}

\subsection{Application to Li's stability conditions}
\label{sub:li-ampleness}

Choose a locally free sheaf $\cU$ of weight one and positive rank
on $\scX$. Recall from \cref{sub:preBr} that
$[\mathcal A_\cU]=-\alpha$ and that Morita equivalence identifies
$\cD$ with the bounded derived category of coherent left
$\mathcal A_\cU$-modules. Let $\tau$ be the stability condition on
$\cD$ obtained by transporting Z.~Li's stability condition for this
algebra \cite[Theorem~1.1 and \S4.2.1, before Lemma~4.2]{Li2026twisted}.
Denote by $\Sigma_\tau$ its connected component in $\Stab(\scX,1)$
with respect to the full numerical lattice.

\begin{proof}[Proof of \cref{intro:ample}]
Choose a compact generator $H$ of $\rmD_\qc(X)$
\cite[Tags~09IS and~09M1]{stacks-project}. Thus $\Hom(H,-)$
commutes with arbitrary direct sums and an object $F$ vanishes
if $\Hom(H,F[i])=0$ for all $i\in\bZ$. By
\cite[Lemma~3.3]{Li2026twisted}, $\mathcal A_\cU\otimes H$
classically generates $\operatorname{Perf}(X,\mathcal A_\cU)$.
Let $G$ be its image in $\cD$. Morita equivalence preserves the
numerical lattice, Hom spaces and masses for the corresponding
stability conditions. Thus Li's estimate for $\tau$ and its extension
to the entire component
\cite[Proposition~5.5, (5.7), and Corollary~5.6]{Li2026twisted}
give the required linear bound for every $\sigma\in\Sigma_\tau$.
The result follows from \cref{prop:fixed-phase,thm:mass-ampleness}.
\end{proof}

\clearpage
\setlength{\bibitemsep}{0pt plus 0.5pt}
\AtNextBibliography{\linespread{1.04}\small}
\printbibliography

@article{Alper2013Good,
  author = {Alper, Jarod},
  title = {Good moduli spaces for {Artin} stacks},
  journal = {Ann. Inst. Fourier (Grenoble)},
  volume = {63},
  number = {6},
  year = {2013},
  pages = {2349--2402},
  doi = {10.5802/aif.2833},
  eprint = {0804.2242},
  archivePrefix = {arXiv},
  url = {https://aif.centre-mersenne.org/item/AIF_2013__63_6_2349_0/}
}

@article{BLMNPS2021,
  author = {Bayer, Arend and Lahoz, Mart{\'i} and Macr{\`i}, Emanuele and Nuer, Howard and Perry, Alexander and Stellari, Paolo},
  title = {Stability conditions in families},
  journal = {Publ. Math. Inst. Hautes {\'E}tudes Sci.},
  volume = {133},
  pages = {157--325},
  year = {2021},
  doi = {10.1007/s10240-021-00124-6},
  url = {https://www.numdam.org/item/10.1007/s10240-021-00124-6.pdf}
}

@Article{BMmmp,
author={Bayer, Arend
and Macr{\`i}, Emanuele},
title={{MMP} for moduli of sheaves on {K3}s via wall-crossing: {nef} and movable cones, {Lagrangian} fibrations},
journal={Invent. Math.},
year={2014},
month={12},
day={01},
volume={198},
number={3},
pages={505-590},
issn={1432-1297},
doi={10.1007/s00222-014-0501-8},
url={https://doi.org/10.1007/s00222-014-0501-8}
}

@article {BMprojectivity,
    AUTHOR = {Bayer, Arend and Macr{\`i}, Emanuele},
     TITLE = {Projectivity and birational geometry of {B}ridgeland moduli
              spaces},
   JOURNAL = {J. Amer. Math. Soc.},
  FJOURNAL = {Journal of the American Mathematical Society},
    VOLUME = {27},
      YEAR = {2014},
    NUMBER = {3},
     PAGES = {707--752},
      ISSN = {0894-0347},
       DOI = {10.1090/S0894-0347-2014-00790-6},
       URL = {https://doi.org/10.1090/S0894-0347-2014-00790-6},
}

@article{BMS2016,
  author      = {Bayer, Arend and Macr{\`i}, Emanuele and Stellari, Paolo},
  title       = {The space of stability conditions on abelian threefolds, and on some {Calabi--Yau} threefolds},
  journal     = {Invent. Math.},
  volume      = {206},
  number      = {3},
  pages       = {869--933},
  year        = {2016},
  doi         = {10.1007/s00222-016-0665-5},
  eprint      = {1410.1585},
  eprinttype  = {arxiv},
  eprintclass = {math.AG},
  url         = {https://arxiv.org/abs/1410.1585},
  ids         = {BayerMacriStellari2016}
}

@article{BejleriElmantoSatriano2025,
  author = {Bejleri, Dori and Elmanto, Elden and Satriano, Matthew},
  title = {Proper Splittings and Projectivity for Good Moduli Spaces},
  journal = {Int. Math. Res. Not. IMRN},
  volume = {2025},
  number = {14},
  eid = {rnaf222},
  year = {2025},
  doi = {10.1093/imrn/rnaf222},
  eprint = {2408.11057},
  eprinttype = {arxiv},
}

@article {bergh-lunts-schnurer,
    AUTHOR = {Bergh, Daniel and Lunts, Valery A. and Schn\"{u}rer, Olaf M.},
     TITLE = {Geometricity for derived categories of algebraic stacks},
   JOURNAL = {Selecta Math. (N.S.)},
  FJOURNAL = {Selecta Mathematica. New Series},
    VOLUME = {22},
      YEAR = {2016},
    NUMBER = {4},
     PAGES = {2535--2568},
      ISSN = {1022-1824},
       DOI = {10.1007/s00029-016-0280-8},
       URL = {https://doi.org/10.1007/s00029-016-0280-8},
}

@article{BerghSchnurer2021,
  author  = {Bergh, Daniel and Schn{\"u}rer, Olaf M.},
  title   = {Decompositions of derived categories of gerbes and of families of {B}rauer--{S}everi varieties},
  journal = {Doc. Math.},
  volume  = {26},
  pages   = {1465--1500},
  year    = {2021},
  eprint  = {1901.08945},
  eprinttype = {arxiv},
}

@article{bernardara2009semiorthogonal,
  title={A semiorthogonal decomposition for {Brauer--Severi} schemes},
  author={Bernardara, Marcello},
  journal={Math. Nachr.},
  volume={282},
  number={10},
  pages={1406--1413},
  year={2009},
  publisher={Wiley Online Library}
}

@article{bridgeland2007stability,
  author     = {Bridgeland, Tom},
  title      = {Stability conditions on triangulated categories},
  journal    = {Ann. of Math. (2)},
  volume     = {166},
  number     = {2},
  pages      = {317--345},
  year       = {2007},
  doi        = {10.4007/annals.2007.166.317},
  eprint     = {math/0212237},
  eprinttype = {arxiv},
  publisher  = {JSTOR},
  ids        = {Bridgeland2007}
}

@article {briK3,
    AUTHOR = {Bridgeland, Tom},
     TITLE = {Stability conditions on {$K3$} surfaces},
   JOURNAL = {Duke Math. J.},
  FJOURNAL = {Duke Mathematical Journal},
    VOLUME = {141},
      YEAR = {2008},
    NUMBER = {2},
     PAGES = {241--291},
      ISSN = {0012-7094},
       DOI = {10.1215/S0012-7094-08-14122-5},
    eprint = {math/0307164v2},
eprinttype = {arxiv},
}

@misc{ChengFullSupport2026,
  author     = {Cheng, Yiran},
  title      = {A remark on the full support property},
  year       = {2026},
  eprint     = {2608.14540v1},
  eprinttype = {arxiv},
}

@misc{ChengFeyzbakhsh2026,
  author        = {Cheng, Yiran and Feyzbakhsh, Soheyla},
  title         = {Stability conditions on threefolds},
  year          = {2026},
  eprint        = {2607.04788},
  archivePrefix = {arXiv},
  primaryClass  = {math.AG}
}

@incollection{DebarreMacriCompleteCurves,
  author = {Debarre, Olivier and Macr{\`i}, Emanuele},
  title = {Complete curves in the moduli space of polarized {K3} surfaces and hyper-{K\"ahler} manifolds},
  booktitle = {Perspectives on Four Decades of Algebraic Geometry, Volume 1},
  series = {Progress in Mathematics},
  volume = {351},
  pages = {207--232},
  publisher = {Birkh\"auser},
  address = {Cham},
  year = {2025},
  doi = {10.1007/978-3-031-66230-0_8},
  eprint = {2108.00429},
  eprinttype = {arxiv},
}

@article{FujinoMiyamoto2023,
  author = {Fujino, Osamu and Miyamoto, Keisuke},
  title = {{Nakai--Moishezon} ampleness criterion for real line bundles},
  journal = {Math. Ann.},
  volume = {385},
  number = {1-2},
  pages = {459--470},
  year = {2023},
  doi = {10.1007/s00208-021-02354-9},
  eprint = {2101.00806},
  eprinttype = {arxiv},
}

@article{HallRydh2017,
  author  = {Hall, Jack and Rydh, David},
  title   = {Perfect complexes on algebraic stacks},
  journal = {Compos. Math.},
  volume  = {153},
  number  = {11},
  pages   = {2318--2367},
  year    = {2017},
  doi     = {10.1112/S0010437X17007394},
  eprint  = {1405.1887},
  eprinttype = {arxiv}
}

@misc{HLR25,
  author        = {Halpern-Leistner, Daniel and Robotis, Antonios-Alexandros},
  title         = {The space of augmented stability conditions},
  year          = {2025},
  eprint        = {2501.00710v2},
  archivePrefix = {arXiv},
  primaryClass  = {math.AG},
  note          = {Version 2, May 2026}
}

@article{HLT,
  author  = {Honigs, Katrina and Lieblich, Max and Tirabassi, Sofia},
  title   = {{Fourier--Mukai} partners of {Enriques} and bielliptic surfaces in positive characteristic},
  journal = {Math. Res. Lett.},
  volume  = {28},
  number  = {1},
  pages   = {65--91},
  year    = {2021},
  doi     = {10.4310/MRL.2021.v28.n1.a3},
  url     = {https://arxiv.org/abs/1708.03409}
}

@misc{HP24,
  author        = {Hotchkiss, James and Perry, Alexander},
  title         = {The period-index conjecture for abelian threefolds and {D}onaldson--{T}homas theory},
  year          = {2024},
  eprint        = {2405.03315},
  archivePrefix = {arXiv},
  primaryClass  = {math.AG},
  note          = {Version 2}
}

@book{HL2010,
  title={The Geometry of Moduli Spaces of Sheaves},
  author={Huybrechts, Daniel and Lehn, Manfred},
  year={2010},
  publisher={Cambridge University Press}
}

@unpublished{deJong-Gabber,
  author  = {de Jong, A. J.},
  title   = {A result of {G}abber},
  note    = {Preprint},
  url     = {https://www.math.columbia.edu/~dejong/papers/2-gabber.pdf}
}

@article{KnudsenMumford1976,
  author  = {Knudsen, Finn and Mumford, David},
  title   = {The projectivity of the moduli space of stable curves. {I}:
             {Preliminaries on \mkbibquote{det} and \mkbibquote{Div}}},
  journal = {Math. Scand.},
  volume  = {39},
  year    = {1976},
  pages   = {19--55},
  doi     = {10.7146/math.scand.a-11642}
}

@book{Lazarsfeld2004I,
  author    = {Lazarsfeld, Robert},
  title     = {Positivity in Algebraic Geometry {I}},
  subtitle  = {Classical Setting: Line Bundles and Linear Series},
  series    = {Ergebnisse der Mathematik und ihrer Grenzgebiete. 3. Folge},
  volume    = {48},
  publisher = {Springer},
  location  = {Berlin},
  year      = {2004},
  doi       = {10.1007/978-3-642-18808-4}
}

@misc{Li2026Remark,
  author = {Li, Chunyi},
  title = {A remark on stability conditions on smooth projective varieties},
  year = {2026},
  eprint = {2601.22994v1},
  archivePrefix = {arXiv},
  primaryClass = {math.AG}
}

@misc{LLLMPStZ26,
  author = {Li, Chunyi and Liu, Zhiyu and Liu, Ziqi and Macr{\`i}, Emanuele and Perry, Alexander and Stellari, Paolo and Zhao, Xiaolei},
  title = {Stability conditions and moduli spaces on projective families},
  year = {2026},
  eprint = {2607.28411v1},
  archivePrefix = {arXiv},
  primaryClass = {math.AG}
}

@misc{Li2026twisted,
  author        = {Li, Zhirui},
  title         = {Stability conditions on twisted derived categories {I}: existence and full numerical support},
  year          = {2026},
  eprint        = {2611.16953v1},
  archivePrefix = {arXiv},
  primaryClass  = {math.AG}
}

@article{Lieblich2006complexes,
  author  = {Lieblich, Max},
  title   = {Moduli of complexes on a proper morphism},
  journal = {J. Algebraic Geom.},
  volume  = {15},
  number  = {1},
  pages   = {175--206},
  year    = {2006},
  doi     = {10.1090/S1056-3911-05-00418-2},
}

@article{Lie2007,
  author  = {Lieblich, Max},
  title   = {Moduli of twisted sheaves},
  journal = {Duke Math. J.},
  volume  = {138},
  number  = {1},
  pages   = {23--118},
  year    = {2007},
  doi     = {10.1215/S0012-7094-07-13812-2},
  ids     = {Lie-preprint-v2}
}

@article{MYYSomeModuli,
  author = {Minamide, Hiroki and Yanagida, Shintarou and Yoshioka, K{\={o}}ta},
  title = {Some moduli spaces of {Bridgeland}'s stability conditions},
  journal = {Int. Math. Res. Not. IMRN},
  volume = {2014},
  number = {19},
  pages = {5264--5327},
  year = {2014},
  doi = {10.1093/imrn/rnt126},
}

@article{MYY2018,
  author  = {Minamide, Hiroki and Yanagida, Shintarou and Yoshioka, K{\={o}}ta},
  title   = {The wall-crossing behavior for {B}ridgeland's stability conditions on abelian and {K3} surfaces},
  journal = {J. Reine Angew. Math.},
  volume  = {735},
  pages   = {1--107},
  year    = {2018},
  doi     = {10.1515/crelle-2015-0010},
}

@article{Nuer2014Enriques,
  author = {Nuer, Howard},
  title = {Projectivity and birational geometry of {Bridgeland} moduli spaces on an {Enriques} surface},
  journal = {Proc. Lond. Math. Soc. (3)},
  volume = {113},
  number = {3},
  pages = {345--386},
  year = {2016},
  doi = {10.1112/plms/pdw033},
}

@article{Nuer2021bielliptic,
  author     = {Nuer, Howard},
  title      = {Stable sheaves on bielliptic surfaces: from the classical to the modern},
  journal    = {Math. Z.},
  volume     = {309},
  number     = {3},
  eid        = {39},
  year       = {2025},
  doi        = {10.1007/s00209-024-03659-6},
}

@unpublished{NTTWalls,
  author = {Nuer, Howard and Tajakka, Tuomas and Tirabassi, Sofia},
  title  = {{Fourier--Mukai} realizations of walls on twisted surfaces},
  note   = {Companion manuscript}
}

@article{taj,
    author = {Tajakka, Tuomas},
    title = {{Uhlenbeck} compactification as a {Bridgeland} moduli space},
    journal = {Int. Math. Res. Not. IMRN},
    year = {2023},
    volume = {2023},
    number = {6},
    pages = {4952--4997},
    issn = {1073-7928},
    doi = {10.1093/imrn/rnab372},
    eprint = {2007.12237},
    eprinttype = {arxiv},
}

@online{stacks-project,
  author       = {{The Stacks Project Authors}},
  title        = {{The Stacks Project}},
  year         = {2026},
  url          = {https://stacks.math.columbia.edu},
  urldate      = {2026-12-20},
}

@Article{Vistoli1989,
author={Vistoli, Angelo},
title={Intersection theory on algebraic stacks and on their moduli spaces},
journal={Invent. Math.},
year={1989},
month={10},
day={01},
volume={97},
number={3},
pages={613-670},
issn={1432-1297},
doi={10.1007/BF01388892},
url={https://doi.org/10.1007/BF01388892}
}

@misc{Yoshioka2016Remarks,
  author = {Yoshioka, K{\={o}}ta},
  title = {Some remarks on {Bridgeland} stability conditions on {K3} and {Enriques} surfaces},
  year = {2016},
  eprint = {1607.04946},
  eprinttype = {arxiv},
}
\end{document}